\documentclass[11pt]{amsart}

\usepackage[margin=1.02in]{geometry}
\usepackage{amsmath,amssymb,amsthm,mathtools}
\usepackage{graphicx}
\usepackage{booktabs}
\usepackage{array}
\usepackage{enumitem}
\usepackage[hidelinks]{hyperref}
\usepackage{lmodern}
\usepackage{microtype}
\usepackage{xcolor}
\usepackage{tikz}
\usepackage{caption}
\usepackage{subcaption}
\usepackage{pdflscape}
\usepackage[section]{placeins}

\newtheorem{theorem}{Theorem}[section]
\newtheorem{proposition}[theorem]{Proposition}
\newtheorem{lemma}[theorem]{Lemma}
\newtheorem{corollary}[theorem]{Corollary}

\theoremstyle{definition}
\newtheorem{definition}[theorem]{Definition}
\newtheorem{remark}[theorem]{Remark}

\newcommand{\CP}{\mathbb{CP}}
\newcommand{\cP}{\overline{\mathbb{CP}}}
\newcommand{\Z}{\mathbb Z}
\newcommand{\R}{\mathbb R}
\newcommand{\Diff}{\operatorname{Diff}}
\newcommand{\htop}{h_{\mathrm{top}}}
\newcommand{\hhom}{h_{\mathrm{hom}}}
\newcommand{\diag}{\operatorname{diag}}
\newcommand{\Int}{\operatorname{int}}
\newcommand{\E}{\mathsf E}
\newcommand{\id}{\operatorname{id}}
\newcommand{\transpose}{\mathsf T}

\setlist[itemize]{leftmargin=2.1em}
\setlist[enumerate]{leftmargin=2.4em}
\graphicspath{{figures/}}

\title[Smale minimizers on rational surfaces]{Entropy-minimizing Smale diffeomorphisms\newline on rational surfaces}
\author{Zhijing Wendy Wang}
\author{Amie Wilkinson}
\date{November 30, 2026}
\hypersetup{pdftitle={Entropy-minimizing Smale diffeomorphisms on rational surfaces},pdfauthor={Zhijing Wendy Wang and Amie Wilkinson}}
\begin{document}
\begin{abstract} 
We construct Smale diffeomorphisms $g_n$ (structurally stable diffeomorphisms
with a $0$-dimensional nonwandering set) on
$X_n:=\CP^2\#n\cP^{\,2}$ for $n\ge2$ whose entropy equals their homological entropy: $\htop(g_n)=\hhom(g_n)$.
For $n=2$, we prove that every hyperbolic integral homology action has such a realization.
For every $n\ge2$, we realize the smallest entropy among all smooth homologically hyperbolic diffeomorphisms by a Smale diffeomorphism.
For $n\ge10$, this entropy is the logarithm of Lehmer's number.
Our example on $X_{10}$ is smoothly isotopic to McMullen's Lehmer automorphism, under an appropriate identification of the surfaces.

The methods combine Kirby movies and a branched-cover construction with a fitting theorem of Shub and Sullivan.

\end{abstract}
\maketitle
\begingroup
\small
\vspace*{-18pt}
\tableofcontents
\endgroup
\section{Introduction}
\label{sec:introduction}

Let $f\colon M\to M$ be a smooth ($C^\infty$) diffeomorphism of a closed oriented manifold $M$.  
We define the \emph{homological entropy} $\hhom(f)$ of $f$ by 
\[
\hhom(f):=\max_k\log\rho\bigl(f_{*k}\colon H_k(M;\R)\to H_k(M;\R)\bigr),
\]
where $\rho$ denotes spectral radius. We call $f$ \emph{homologically hyperbolic} if $\hhom(f)>0$. 

Recall that the {\em topological entropy} $\htop(f)$ is a nonnegative invariant that measures the growth in complexity of $f$-orbits under iteration (see \cite[Section~3.1]{KatokHasselblatt1995}).
Unlike the homological entropy, $\htop(f)$ can vary extensively within an isotopy class: for example, in dimension at least $2$, the isotopy class of the identity map, which has topological entropy $0$, carries diffeomorphisms of arbitrarily large topological entropy. Nonetheless $\hhom(f)$ is always a lower bound for $\htop(f)$:
Yomdin's resolution \cite{Yomdin1987} of Shub's entropy conjecture for smooth diffeomorphisms gives
\begin{equation}
  \htop(f)\ge \hhom(f).
  \label{eq:yomdin-introduction}
\end{equation}
When $f$ is homologically hyperbolic, \eqref{eq:yomdin-introduction} gives a meaningful lower bound on $\htop(f)$.

This raises a natural realization question, originally posed by Shub and Sullivan \cite[Section~4, p.~131]{ShubSullivan1975}: given a diffeomorphism $f$, can one find a smooth diffeomorphism $g$ that is isotopic to $f$ (or, more weakly, homotopic to $f$) whose topological entropy achieves the homological lower bound?

The answer is not always ``yes'': for example, on surfaces, homeomorphisms belonging to Torelli pseudo-Anosov mapping classes (which act trivially on homology) with stretch factor $\lambda>1$ have homological entropy $0$ but topological entropy bounded below by $\log\lambda$ (see, e.g. \cite{FarbLeiningerMargalit2008}). 

In this paper, we consider this attainment question on $4$-dimensional simply connected manifolds, and in particular on the rational surfaces
\[
  X_n:=\CP^2\#n\cP^{\,2},
\]
obtained by blowing up $\CP^2$ at $n$ points. The dynamics of complex automorphisms of $X_n$ have been studied extensively \cite{McMullen2007Blowups,Uehara2016}; the dynamics of general smooth diffeomorphisms less so (see, however,
\cite{Lee2024Nielsen,LeeLewisRaman2025} on realizing finite-order homology actions
by diffeomorphisms of the same order, and \cite{Lee2025Isotropic} on realizing
actions fixing a homology class of square zero represented by a sphere).  

For $X_0$ and $X_1$, the homological entropy of any mapping class is always zero, so we aim to attain the lower bound $\htop(f)=\hhom(f)$ on $X_n$, $n\ge2$. The minimizers we construct here have a particularly nice property which we now define.

We call a diffeomorphism $f$ a \emph{Smale diffeomorphism} if it is $C^1$-structurally stable\footnote{A diffeomorphism $f$ is {\em structurally stable} if every $g$ sufficiently $C^1$-close to $f$ is topologically conjugate to $f$.} and its nonwandering set\footnote{The {\em nonwandering set} $NW(f)$ of $f$ is the set of points $x$ such that for every neighborhood $U$ of $x$, there is an integer $k\ge1$ with $f^k(U)\cap U\neq \emptyset$. It follows from Ma\~n\'e's theorem \cite{Mane1987} that structural stability implies \emph{Axiom A}: $NW(f)$ is hyperbolic and is equal to the closure of the periodic points of $f$. 
} $NW(f)$ is $0$-dimensional. 
Smale diffeomorphisms have a particularly simple dynamical description
\cite[Theorem~6.2 and Corollary~6.3]{Smale1967}: there exists a decomposition
\[
 NW(f)=\Lambda_1\sqcup\cdots\sqcup\Lambda_K
\]
into compact $f$-invariant sets, called its \emph{basic sets}, such that
\begin{itemize}
    \item each $\Lambda_i$ is either a periodic orbit or the restriction
    $f|_{\Lambda_i}$ is topologically conjugate to an irreducible subshift of finite type
    \cite{Bowen1970Entropy}; and
    \item for every $x\in M$, there exist $i,j\in\{1,\ldots,K\}$ such that
    \[
      \operatorname{dist}(f^{-n}(x),\Lambda_i)\longrightarrow0,
      \quad\hbox{ and }\,
      \operatorname{dist}(f^n(x),\Lambda_j)\longrightarrow0,
    \]
as $n\to\infty$.
\end{itemize}

We now state our main results.

\subsection{Entropy minimization in every homology class}
Our first result concerns the problem of finding a diffeomorphism whose topological entropy equals its homological entropy.  
\begin{theorem}
\label{thm:universal-X2}
For every homologically hyperbolic diffeomorphism $f\colon X_2\to X_2$, there exists a fitted (as defined in Section~\ref{sec:crossing-entropy}) Smale diffeomorphism $g$ \emph{homotopic} to $f$ satisfying
\[
 \htop(g)=\hhom(f).
\]
\end{theorem}

Thus every homologically hyperbolic homotopy class of diffeomorphisms on $X_2$ contains a fitted Smale entropy minimizer.  In particular, the corresponding subshifts of finite type are determined by finite data describing how the map acts on a handle decomposition adapted to the dynamics.

For $n\ge3$, we do not know whether {\em every} such class on $X_n$ contains a minimizer, though the constructions on $X_2$ do extend to some mapping classes $X_n$.
Attainment in every smooth \emph{isotopy} class remains open, even for $n=2$.

\subsection{Minimum entropy of a manifold}

For a closed oriented surface $S_g$ of genus $g\ge2$, a classical problem is to determine the least dilatation $\delta_g>1$ of an orientation-preserving pseudo-Anosov homeomorphism \cite{Penner1991,LanneauThiffeault2011}.
Its logarithm is the least topological entropy among these homeomorphisms and is an invariant of $S_g$.
We propose here two related invariants for an arbitrary smooth manifold, replacing pseudo-Anosov mapping classes with homologically hyperbolic classes.

For a closed, oriented smooth manifold $M$ of dimension at least $2$, we define the {\em least positive homological growth of $M$} by
\begin{equation}
 \eta_H(M):=\inf\{\hhom(f): f\in\Diff^\infty_+(M),\ \hhom(f)>0\},
 \label{eq:eta-H-definition}
\end{equation}
and the {\em least entropy of $M$ in a hyperbolic homological class} by
\begin{equation}
 \mu_H(M):=\inf\{\htop(f): f\in\Diff^\infty_+(M),\ \hhom(f)>0\},
 \label{eq:mu-H-definition}
\end{equation}
where in both definitions we adopt the convention $\inf\emptyset=+\infty$.
Yomdin's inequality \eqref{eq:yomdin-introduction} gives $\eta_H(M)\le\mu_H(M)$. 

Whenever the defining set is nonempty, $\eta_H(M)$ is a positive minimum: the action on free integral homology has fixed rank, and a bound on its spectral radius bounds all coefficients of its monic integral characteristic polynomial.
It follows that only finitely many homological entropy values lie in any bounded interval. Since every smooth diffeomorphism of a compact
manifold has finite entropy, either
$0<\eta_H(M)\le\mu_H(M)<+\infty$ or the defining sets are empty.
The restriction $\hhom(f)>0$ is essential in this definition: restricting only to $\htop(f)>0$ would give an infimum of zero.\footnote{Inside a small coordinate ball, cyclically permute $N$ disjoint subballs and insert a fixed local horseshoe map of entropy $H>0$ at one step, choosing the extension to the invariant complement to have zero entropy. The $N$th iterate has entropy $H$, so the resulting smooth diffeomorphism has entropy $H/N\to0$. This construction works in every dimension at least $2$.}


Both $\mu_H(M)$ and $\eta_H(M)$ are invariants of the oriented smooth manifold, and both can distinguish homeomorphic smooth structures: see Remark~\ref{r=Barlow} below.
Our second result computes these invariants for the rational surfaces $X_n$ and proves attainment.

\begin{theorem}
\label{thm:global-minima}
For $2\le n\le9$, there exists a 
fitted Smale diffeomorphism $g_n\colon X_n\to X_n$
with 
\[\htop(g_n) = \hhom(g_n) = \mu_H(X_n) =\eta_H(X_n).\]
More precisely,
\[
\mu_H(X_2)=\log(2+\sqrt3)\quad\text{and}\quad \mu_H(X_n)=\log\lambda_n\quad(3\le n\le9),
\]
where, for every $n\ge3$, $\lambda_n>1$ denotes the largest real root of
\begin{equation}
 p_n(t):=t^{n+1}-t^{n-1}-t^{n-2}-t^3-t^2+1.
 \label{eq:intro-polynomial}
\end{equation}
\end{theorem}

For $n\ge10$, work of McMullen and Li--Li
\cite{McMullen2002Coxeter,LiLi2006} implies that
$\mu_H(X_n)=\log\lambda_{\mathrm Le}$, where
$\lambda_{\mathrm Le}=1.176280818\ldots$ is Lehmer's number. McMullen's holomorphic example on $X_{10}$ attains this value \cite{McMullen2007Blowups}, as do its further fixed-point blowups.
We obtain fitted Smale diffeomorphisms attaining the same value by a different construction.
\begin{theorem}\label{thm:lehmer-fitted-intro}
For every $n\ge10$, there is a Smale diffeomorphism
$f_n\colon X_n\to X_n$ with
\[
 \htop(f_n)=\hhom(f_n)=\mu_H(X_n)=\eta_H(X_n)=\log\lambda_{\mathrm Le}.
\]
For $n=10$, the map can be chosen smoothly isotopic to McMullen's Lehmer automorphism, after identifying its complex surface with $X_{10}$.
\end{theorem}
Section~\ref{subsec:lehmer-fitted} gives the construction on $X_{10}$; Appendix~\ref{subsec:mcmullen-isotopy} identifies its smooth isotopy class.

\begin{remark}
\label{rem:gromov-yomdin}
For $2\le n\le9$, every holomorphic automorphism of $X_n$ has zero entropy for any compatible complex structure.
To see this, recall that for holomorphic automorphisms of compact K\"ahler surfaces, the Gromov--Yomdin theorem \cite{Gromov2003,Yomdin1987} identifies topological and homological entropy with the logarithm of the spectral radius of the action on $H^{1,1}(X;\R)$.

Every complex structure on $X_n$ is K\"ahler because $b_1(X_n)=0$ \cite{Buchdahl1999}. A holomorphic automorphism fixes its canonical class $K$, with $K^2=9-n$, and preserves the intersection form. When $n=9$, the class $K$ is nonzero because it is characteristic and the intersection form is odd. Therefore, the form is negative definite on $K^\perp$ when $n<9$, and negative definite on $K^\perp/\R K$ when $n=9$. All cohomological eigenvalues therefore have modulus one, so both entropies vanish. 

In particular, the positive-entropy minimizers in Theorem~\ref{thm:global-minima} are not homotopic to a holomorphic automorphism. This contrasts with the Lehmer minimizer on $X_{10}$ in Theorem~\ref{thm:lehmer-fitted-intro}.
\end{remark}

\begin{remark}\label{r=Barlow} Here is an example that shows that both $\eta_H$ and  $\mu_H$ can distinguish homeomorphic manifolds with different smooth structures.
The Barlow surface $B$ is homeomorphic to $X_8$ and is a minimal simply connected surface of general type, with its canonical class satisfying $K_B^2=1$ \cite[pp.~844--845]{CataneseLeBrun1997}.
Every orientation-preserving diffeomorphism of $B$ preserves $\{\pm K_B\}$ \cite[Theorem~1, p.~104]{Brussee1996}.
Since its intersection form has signature $(1,8)$, the intersection form on $K_B^\perp$ is negative definite, so every homological eigenvalue has modulus one. Consequently
\[
 \eta_H(B)=\mu_H(B)=+\infty,
 \]
 whereas Theorem~\ref{thm:global-minima}  gives
\[
 0<\eta_H(X_8)=\mu_H(X_8)<+\infty.
\]

\end{remark}
\begin{remark}
\label{rem:robust-minima}
The entropy minimizers constructed here are structurally stable. Their dynamical properties persist on $C^1$-open sets in $\Diff^\infty_+(X_n)$: every sufficiently $C^1$-small perturbation has the same entropy, homology action, and symbolic dynamics on its basic sets. In particular, a neighborhood of each constructed minimizer attaining $\mu_H(X_n)$ consists of minimizers attaining $\mu_H(X_n)$.
\end{remark}

\subsection{Proof strategy and organization}

The least positive homological entropy $\eta_H(X_n)$ on $X_n$ can be computed explicitly using the Coxeter-group description of the homological actions on $H_2(X_n;\Z)$ and McMullen's spectral radius bounds. This is carried out in Section~\ref{sec:homological-minima}.

To realize these homological entropies as topological entropy, we use the fitting theorem of Shub and Sullivan~\cite[Theorem~1.1, p.~114]{ShubSullivan1975}, recalled in Section~\ref{sec:kirby-fitting}.
Starting with a diffeomorphism that (transversely) preserves a handle filtration, the fitting construction produces a smoothly isotopic Smale diffeomorphism whose entropy is determined by the (unsigned) geometric intersection matrices between cocores and images of cores. 

The main geometric task is therefore to construct a diffeomorphism and a handle decomposition for which these matrices have the same maximal spectral radius as the induced homology action.

For $2\le n\le9$, we work with fixed handle presentations with one $0$-handle, $n+1$ many $2$-handles in the middle, and one $4$-handle.
We construct the required diffeomorphisms using handle slides. A handle slide replaces one core by its band sum with a framed parallel of another core. Therefore, the intersections between cocores and the new cores can be calculated explicitly.
We represent the handle decomposition by the Kirby diagram, which depicts how the $2$-handles are attached to the boundary of the $0$-handle $\partial B^4=S^3$, by drawing framed links for the attaching regions. A handle slide corresponds to a Kirby move. A sequence of Kirby moves, called a Kirby movie, that starts and ends with the same configuration gives a diffeomorphism of $X_n$. In our construction, its geometric intersection matrix is the product of the matrices for the slides and the closing identification. 

The remaining job is to find closed Kirby movies whose geometric intersection matrices realize the homological entropy. Section~\ref{sec:X_2blocks} supplies the movies realizing the generators needed for $X_2$ and proves Theorem~\ref{thm:universal-X2}.
Section~\ref{sec:X_nmovies} gives a further movie and adds permutations of handles to realize entropy-minimizing matrices for $3\le n\le9$.

For $n\ge10$, the least positive homological entropy is $\eta_H(X_n)=\log\lambda_{\mathrm Le}$, and $\mu_H(X_n)=\eta_H(X_n)$. We construct a different handle decomposition to realize $\lambda_{\mathrm Le}$ as the spectral radius of a geometric intersection matrix in Section~\ref{sec:10blup}. Starting with a realization by a product of Dehn twists on an embedded surface in $X_n$, we extend it to a diffeomorphism of $X_n$ using an open book construction, and construct a handle filtration preserved by the diffeomorphism, whose geometric intersection matrix has the same growth rate as the corresponding matrix on the surface.
Appendix~\ref{subsec:mcmullen-isotopy} identifies the resulting smooth isotopy class on $X_{10}$ with McMullen's Lehmer automorphism.

\subsection{Earlier work}
Entropy minimization in a homotopy class is classical for surfaces: pseudo-Anosov homeomorphisms minimize entropy in their homotopy classes \cite[pp.~194--195]{FathiShub1979}, with a lower bound given by growth of the induced fundamental group automorphism \cite[Section~II, p.~189]{FathiShub1979}.
Affine maps also minimize entropy in their homotopy classes on nilmanifolds \cite[Theorem~B]{MarzantowiczPrzytycki2008}.
Related lower bounds have been studied using twisted cohomology and homology in finite covers \cite{Fried1986Twisted,McMullen2013Covers,Liu2020Virtual}.
On simply connected manifolds the fundamental group bound vanishes.

To our knowledge, the first methods developed to realize homological data by structurally stable diffeomorphisms appear in the work of Shub and Sullivan mentioned above
\cite{Shub1974,ShubSullivan1975}. This is the fitting method on which our constructions rely.  They used this method to construct Morse--Smale diffeomorphisms (of entropy $0$) on simply connected manifolds in dimensions $\ge6$, whenever a homological obstruction that they compute vanishes. 

Around a decade later, Fried explored the question of realizing minimal homological entropy by non-algebraic Smale diffeomorphisms.  Using fitting and word maps, he obtained new examples in
\cite{Fried1982,Fried1986}. In a process he calls ``isentropic fitting,'' Fried constructs in \cite{Fried1982} Smale diffeomorphisms isotopic to certain Anosov toral automorphisms and having the same entropy, with new examples in dimensions $3$ and $4$.  In \cite{Fried1986}, he shows that every smooth isotopy class on $S^3\times S^3$ contains a fitted representative attaining its homological entropy. The algebraic arguments in Section~\ref{sec:rank-three} are largely motivated by Fried's methods.

Shub has asked whether every isotopy class on a simply connected manifold has structurally stable representatives with entropy arbitrarily close to this bound \cite[Section~4.2, Problem~(11)]{Shub2006}. Our constructions attain the bound exactly in the smooth isotopy classes they produce. Finally, in their work on K3 surfaces, Farb and Looijenga ask whether every nontrivial smooth isotopy class contains an entropy-minimizing representative \cite[Question~1.4]{FarbLooijenga2025Entropy}.  They also construct such minimizers for some Kummer hyperbolic mapping classes.
Thakar \cite[Theorem~1.1 and Section~3]{Thakar2026} extends their construction
to a $7$-dimensional Joyce manifold with holonomy $G_2$, producing diffeomorphisms
in infinitely many distinct mapping classes with $\htop(f)=\hhom(f)>0$.

 We have written two companion papers \cite{WangWilkinsonSmaleFitting, WangWilkinsonFL} where we study entropy minimizing and reduction on other closed, simply connected manifolds.
 In  \cite{WangWilkinsonSmaleFitting}, we consider manifolds of dimension at least $6$, where a simpler argument gave entropy minimizing diffeomorphisms in many mapping classes.
 In \cite{WangWilkinsonFL}, we consider the Farb--Looijenga mapping classes on K3 surfaces, and give fitted Smale diffeomorphisms in these mapping classes that minimizes entropy or has lower entropy than the Farb-Looijenga diffeomorphisms.

\subsection{Questions}
Our constructions suggest some interesting questions.
\begin{enumerate}
\item Does every prescribed {\em smooth isotopy class} with hyperbolic action on
$X_2$ contain a representative attaining its homological entropy? It is not known whether homotopic diffeomorphisms of $X_2$ must be
smoothly isotopic. Equivalently, it is not known whether its
\emph{Torelli group}, the kernel of the action of smooth isotopy classes on $H_2(X_2;\Z)$, is trivial.
\item Does every smoothly realized hyperbolic action on $X_n$, $n\ge3$, admit a fitted entropy-minimizing realization? 
\item Can the other homological entropy values realized by McMullen's essential automorphisms on $X_n$, $n>10$, also be attained by fitted Smale diffeomorphisms in the same smooth isotopy classes?
\end{enumerate}

\section*{Acknowledgements} We thank Benson Farb for suggesting we explore the realization problem on $X_n$ and for many illuminating conversations on the subject. Chris Leininger suggested the use of Bestvina--Handel \cite{BestvinaHandel1995} in the proof of Theorem~\ref{thm:lehmer-fitted-intro}.
We also thank Curtis McMullen for pointing out the work of Kim \cite{Kim2025MappingClasses} and other insights into the problems considered here.

\section*{AI Disclosure}
Generative AI was used in the development of this paper.  We view its role in this work as that of a  collaborator, and as with human collaborators, it is difficult and not necessarily desirable to attribute specific  ideas to individual contributors. However, we recognize a need in this transitional period to attempt such an accounting, and here is our best effort at it.

A chatbot assisted with literature searches, helped implement the details of many ideas proposed by the authors, including carrying out extensive computations arising from these ideas. Primarily these contributions took place during the summer of 2026. An October model also made a crucial contribution by suggesting the use of an open-book decomposition in the construction of the entropy minimizers in Theorem~\ref{thm:lehmer-fitted-intro}.

The authors have written the paper, partly based on preliminary AI-generated notes, and take full responsibility for its final content, including both mathematical arguments and historical background.

\section{Integral Lorentz groups and homological minima}
\label{sec:homological-minima}
We write $O(1,n;\Z)$ for the group of integral isometries of $H_2(X_n,\Z)$ that preserve the intersection form. Let
\[
 D_n:=\{f_{*2}:f\in\Diff^\infty_+(X_n)\}\subset O(1,n;\Z).
\]
Throughout the paper, matrices act on column coordinate vectors:
if $L(e_j)=\sum_i L_{ij}e_i$, then $x\mapsto Lx$. 

In this section, we provide the algebraic facts and computations used in the paper.
We compute the least positive homological entropy $\eta_H(X_n)$, using McMullen's bounds for Coxeter groups and Li--Li's description of $D_n$. For $2\le n\le9$, we also choose matrices with nonnegative entries for the constructions in Sections~\ref{sec:X_2blocks} and~\ref{sec:X_nmovies}. Subsection~\ref{sec:rank-three} gives the additional algebra needed to realize every hyperbolic action on $X_2$.

\subsection{Homological minima for all \texorpdfstring{$n\ge2$}{n >= 2}}
\label{subsec:point-coxeter-bound}
Recall that we denote by $\eta_H(X_n)$ the least positive homological entropy and by $\mu_H(X_n)$ the least topological entropy among diffeomorphisms in these homology classes, as in Equations~\eqref{eq:eta-H-definition} and \eqref{eq:mu-H-definition}. We compute $\eta_H(X_n)$ as follows.
\begin{proposition}\label{prop:homological-minima}
For every $n\ge2$,
\[
 \eta_H(X_n)=
 \begin{cases}
  \log(2+\sqrt3),&n=2,\\
  \log\lambda_n,&3\le n\le9,\\
  \log\lambda_{\mathrm Le},&n\ge10,
 \end{cases}
\]
where $\lambda_n$ is the largest real root of $$p_n(t)=t^{n+1}-t^{n-1}-t^{n-2}-t^3-t^2+1,$$ and $\lambda_{\mathrm Le}$ is the largest
real root of
\[
 L(t):=t^{10}+t^9-t^7-t^6-t^5-t^4-t^3+t+1.
\]
For $n\ge10$, one also has $\mu_H(X_n)=\eta_H(X_n)$, attained by a holomorphic automorphism of a projective surface diffeomorphic to $X_n$.
\end{proposition}
The proof will be given in Subsection~\ref{subsubsec:proofhommin}.

\subsubsection{Coxeter groups and reflection generators}\label{subsubsec:coxeter-generators}
A \emph{Coxeter group} is a group with specified generators
$s_0,\ldots,s_\ell$ and presentation
\[
 W=\langle s_0,\ldots,s_\ell\mid s_i^2=1,
       \ (s_is_j)^{m_{ij}}=1\ (i\ne j)\rangle,
\]
where $m_{ij}=m_{ji}\in\{2,3,\ldots\}\cup\{\infty\}$ and $m_{ij}=\infty$ if no relation is imposed on $s_is_j$.
Its \emph{geometric representation} acts on a real vector space with basis $e_0,\ldots,e_\ell$ by
\[
 s_i(x)=x-2\langle x,e_i\rangle e_i,\] with the symmetric bilinear form given by
\[ \langle e_i,e_i\rangle=1,\qquad
 \langle e_i,e_j\rangle=-\cos(\pi/m_{ij})\quad(i\ne j), \qquad \pi/\infty=0.
\]
This representation is faithful by Tits' theorem; see
\cite[Section~3, pp.~161--162]{McMullen2002Coxeter}.

The \emph{Coxeter diagram} records the group structure: its vertices are the generators, and vertices $i,j$ are joined by an edge labeled $m_{ij}$ when $m_{ij}\ge3$. In our diagrams below, we omit the label $3$. No edge means $m_{ij}=2$, i.e., the two generators commute.

A \emph{standard parabolic subgroup} is generated by a subset of the specified generators; it is \emph{proper} when this subset is proper. An element is \emph{essential} if it is not conjugate to an element of a proper standard parabolic subgroup. A \emph{Coxeter element} is a product in which every specified generator occurs exactly once. If the Coxeter diagram is a tree, all Coxeter elements are conjugate; see, e.g., \cite[p.~168]{McMullen2002Coxeter}.

We use the following two bounds of McMullen. 
\begin{theorem}
\label{thm:mcmullen-coxeter-bounds}
Let $W$ be a Coxeter group with specified generators $s_0,\ldots, s_\ell$. Denote by $\rho(w)$ the spectral radius of $w\in W$ in its geometric
representation. The following bounds hold.
\begin{enumerate}[label=\textup{(\roman*)}]
\item Every essential element $w\in W$ satisfies
\[
 \rho(w)\ge\min\{\rho(c):c\text{ is a Coxeter element}\}.
\]
In particular, if the diagram is a tree, then
\begin{equation}\label{eq:mcmullen-essential-bound}
 \rho(w)\ge\rho(s_0s_1\cdots s_\ell)
 \qquad\text{for every essential }w\in W.
\end{equation}
\item For every $w\in W$,
\begin{equation}\label{eq:mcmullen-universal-bound}
 \rho(w)=1\quad\text{or}\quad\rho(w)\ge\lambda_{\mathrm Le}.
\end{equation}
\end{enumerate}
\end{theorem}

We return to the action of $D_n$ on the homology of $X_n$. Take a basis of $H_2(X_n;\Z)$ consisting of the line class $H$ (which lives in the $\CP^2$ part) and the exceptional classes $E_1,\ldots,E_n$ (in the $\cP^{\,2}$'s).  

For $v\in H_2(X_n,\Z), \quad v\cdot v\ne0$, take the reflection
\[
 R_v(z):=z-\frac{2(z\cdot v)}{v\cdot v}v.
\]
For $n\ge3$, we use the reflecting vectors
\begin{equation}\label{eq:point-roots}
 v_0:=H-E_1-E_2-E_3,\qquad
 v_i:=E_i-E_{i+1}\ (1\le i<n),\qquad v_n:=E_n,
\end{equation}
and take $s_i:=R_{v_i}$ and
$\mathcal W_n:=\langle s_0,\ldots,s_n\rangle\le D_n$.

For $n=2$, we use the integral basis
\begin{equation}\label{eq:rank-three-basis}
 U:=H+E_1,\qquad V:=H+E_2,\qquad F:=H+E_1+E_2,
 \qquad
 J:=\begin{pmatrix}0&1&0\\1&0&0\\0&0&-1\end{pmatrix}.
\end{equation}
Here $J$ is the intersection matrix, so in these coordinates $A\in O(1,2;\Z)$ means $A^\transpose JA=J$. 
Set
\begin{equation}\label{eq:B2abc}
     a:=R_F,\qquad b:=R_{U-V},\qquad c:=R_{U+F},\qquad
 \mathcal W_2:=\langle a,b,c\rangle.
\end{equation}

Let
\[
 \mathcal C_n^+
 :=\{x\in H_2(X_n;\R):x\cdot x>0,\ x\cdot H>0\},
\]
and let $O^+(1,n;\Z)$ denote its stabilizer in $O(1,n;\Z)$.
We have the following description of $D_n$.

\begin{lemma}\label{lem:point-smooth-group}
For every $n\ge2$,
\[
 D_n=\{\pm w:w\in\mathcal W_n\}.
\]
For $2\le n\le9$, $\mathcal W_n=O^+(1,n;\Z)$.
Moreover, $\mathcal W_n$ is the geometric representation of the Coxeter group given by the following diagram.
\begin{center}
\begin{tabular}{cl}
$n=2$ &
\begin{tikzpicture}[baseline=-.5ex,x=1.1cm,y=.65cm]
\foreach \i/\x in {b/0,c/1,a/2}
  \node[draw,circle,inner sep=0pt,minimum size=4pt,label=below:{$\i$}] (v\i) at (\x,0) {};
\draw (vb)--node[above] {$4$}(vc);
\draw (vc)--node[above] {$\infty$}(va);
\end{tikzpicture}\\[1.5em]
$n=3$ &
\begin{tikzpicture}[baseline=-.5ex,x=1.1cm,y=.65cm]
\foreach \i/\x in {1/0,2/1,3/2,0/3}
  \node[draw,circle,inner sep=0pt,minimum size=4pt,label=below:{$s_\i$}] (v\i) at (\x,0) {};
\draw (v1)--(v2);
\draw (v2)--node[above] {$4$}(v3);
\draw (v3)--node[above] {$4$}(v0);
\end{tikzpicture}\\[1.5em]
$n=4$ &
\begin{tikzpicture}[baseline=-.5ex,x=1.1cm,y=.65cm]
\foreach \i in {1,2,3,4}
  \node[draw,circle,inner sep=0pt,minimum size=4pt,label=below:{$s_\i$}] (v\i) at (\i-1,0) {};
\node[draw,circle,inner sep=0pt,minimum size=4pt,label=above:{$s_0$}] (v0) at (2,1) {};
\draw (v1)--(v2)--(v3)--(v0);
\draw (v3)--node[above] {$4$}(v4);
\end{tikzpicture}\\[1.5em]
$n\ge5$ &
\begin{tikzpicture}[baseline=-.5ex,x=1.1cm,y=.65cm]
\foreach \i in {1,2,3}
  \node[draw,circle,inner sep=0pt,minimum size=4pt,label=below:{$s_\i$}] (v\i) at (\i-1,0) {};
\node[draw,circle,inner sep=0pt,minimum size=4pt,label=above:{$s_0$}] (v0) at (2,1) {};
\node (dots) at (3,0) {$\cdots$};
\node[draw,circle,inner sep=0pt,minimum size=4pt,label=below:{$s_{n-1}$}] (vn1) at (4,0) {};
\node[draw,circle,inner sep=0pt,minimum size=4pt,label=below:{$s_n$}] (vn) at (5,0) {};
\draw (v1)--(v2)--(v3)--(v0);
\draw (v3)--(dots)--(vn1);
\draw (vn1)--node[above] {$4$}(vn);
\end{tikzpicture}
\end{tabular}
\end{center}
\end{lemma}

\begin{proof}
For $n\ge3$, Li--Li \cite[Definition~2.3 and Theorem~3.1]{LiLi2006} showed that $D_n$ is generated by $R_H,R_{v_0},R_{E_i}$ and $R_{E_1-E_j}$.
The reflections $s_0,\ldots,s_n$ generate these reflections except for $R_H=(-I)\prod_iR_{E_i}$. This shows that $D_n=\{\pm w:w\in \mathcal W_n\}$.
Using the negative intersection form and rescaling each $v_i$ to have square $1$ gives the standard Gram matrix of the displayed Coxeter diagram. Faithfulness of the geometric representation then gives the stated Coxeter presentation. 

For $n=2$, $D_2$ is generated by $R_H,R_{E_1},R_{E_2},R_{E_1-E_2}$ and $R_{H-E_1-E_2}$; see \cite[Section~3, p.~585]{LiLi2006}. The identities
\[
 a=R_{E_1}R_{E_2}R_{H-E_1-E_2}R_{E_1}R_{E_2},\qquad
 b=R_{E_1-E_2},\qquad c=aR_{E_2}a
\]
show that $\mathcal W_2\subset D_2$. Conversely,
\[
 \begin{aligned}
 R_{E_2}&=aca, & R_{E_1}&=b(aca)b,\\
 R_{H-E_1-E_2}&=R_{E_1}R_{E_2}aR_{E_1}R_{E_2},
 & R_H&=(-I)R_{E_1}R_{E_2}.
 \end{aligned}
\]
Together with $-I=R_HR_{E_1}R_{E_2}\in D_2$, these give $D_2=\{\pm w:w\in\mathcal W_2\}$. For the negative intersection form, the unit reflecting vectors $F$, $(U-V)/\sqrt2$, and $-U-F$ have the standard Gram matrix of the displayed Coxeter diagram.

Finally, all the reflections in $\mathcal W_n$ preserve the positive-cone component $\mathcal C_n^+$, whereas $-I$ exchanges the components. Thus for $2\le n\le9$, since $D_n=O(1,n;\Z)$ by Wall's realization theorem~\cite{Wall1964}, we have $\mathcal W_n=O^+(1,n;\Z)$.
\end{proof}

\subsubsection{Proof of the homological minima}\label{subsubsec:proofhommin}
\begin{proof}[Proof of Proposition~\ref{prop:homological-minima}]
For $2\le n\le9$, we first show that every non-essential element in $\mathcal W_n$ has spectral radius one. (Note that this is not true for $n=10$.)
For $n=2$, the maximal proper standard parabolic subgroups $\langle a,b\rangle$ and $\langle b,c\rangle$ are finite, and the only other proper subgroup $\langle a,c\rangle$ fixes the nonzero null vector $U$.
For $n\ge3$, the subgroup omitting $s_j$ fixes
\[
 u_0:=H,\quad u_1:=H-E_1,\quad u_2:=2H-E_1-E_2,\quad
 u_j:=3H-E_1-\cdots-E_j\quad(3\le j\le n),
\] whose self-intersections are $1,0,2,9-j$, respectively.
An isometry fixing a positive vector acts orthogonally on its negative definite complement. If it fixes a nonzero null vector $u$, it acts orthogonally on the negative definite quotient $u^\perp/\R u$ and trivially on $\R u$ and on the quotient by $u^\perp$. In either case all eigenvalues have modulus one.
Thus every $w\in\mathcal W_n$ with $\rho(w)>1$
is essential.

Let $c_2:=cab$ and $c_n:=s_0s_1\cdots s_n$ for $n\ge3$. Since all the diagrams are trees, McMullen's bound in Equation~\ref{eq:mcmullen-essential-bound} gives $\rho(w)\ge\rho(c_n)$ whenever $\rho(w)>1$.
The characteristic polynomials are
\begin{equation}\label{eq:coxeter-characteristic-polynomials}
 \det(tI-c_2)=(t+1)(t^2-4t+1),\qquad
 \det(tI-c_n)=p_n(t)\quad(n\ge3).
\end{equation}
 Hence
\[
 \rho(c_2)=2+\sqrt3,\qquad \rho(c_n)=\lambda_n\quad(3\le n\le9).
\]
Every element of $D_n$ is $\pm w$, and $\rho(-w)=\rho(w)$, so these give the lower bounds.

For $n\ge10$, every element of $D_n$ is still $\pm w$ with $w\in\mathcal W_n$. McMullen's universal bound in Equation~\eqref{eq:mcmullen-universal-bound}, followed by Yomdin's inequality,
gives
\[
 \mu_H(X_n)\ge\eta_H(X_n)\ge\log\lambda_{\mathrm Le}.
\]
McMullen constructs a holomorphic automorphism on a projective ten-point blowup with entropy $\log\lambda_{\mathrm Le}$ and an
invariant cuspidal cubic
\cite[Theorem~1.1 and Corollary~1.3]{McMullen2007Blowups}.
Blowing up its fixed cusp and then repeatedly blowing up a fixed point on the new exceptional curve gives a holomorphic automorphism on $X_n$ whose homological spectral radius remains $\lambda_{\mathrm Le}$. The Gromov--Yomdin formula therefore gives $\mu_H(X_n)=\eta_H(X_n)$ for all $n\ge10$.
\end{proof}

For the construction in Section~\ref{subsec:lehmer-fitted}, we use
the representative
\begin{equation}\label{eq:lehmer-coxeter-representative}
 C_{10}:=R_{E_1-E_2}\cdots R_{E_9-E_{10}}R_{H-E_1-E_2-E_3}
\end{equation}
which satisfies
\[
 \det(tI-C_{10})=(t-1)L(t).
\]

\subsection{Nonnegative representatives attaining the homological minima}
\label{subsec:nonnegative-minimizers}
We now construct nonnegative matrices attaining the homological minima $\eta_H(X_n)$ for $2\le n\le9$. These will be the homology matrices of the Kirby movies constructed in Sections~\ref{sec:X_2blocks} and~\ref{sec:X_nmovies}. 

For $X_2$, in the basis $(U,V,F)$ of
\eqref{eq:rank-three-basis}, take
\begin{equation}\label{eq:minimum-X2-action}
 A_2^{\min}:=\begin{pmatrix}2&1&2\\1&0&0\\2&0&1\end{pmatrix}.
\end{equation}
It satisfies
\[
 (A_2^{\min})^\transpose JA_2^{\min}=J,\qquad
 \det(tI-A_2^{\min})=(t+1)(t^2-4t+1),
\]
so $\log\rho(A_2^{\min})=\eta_H(X_2)$.

For $n\ge3$, use the ordered integral basis
\begin{equation}\label{eq:basisxn}
     \mathcal E_n:=
 (E_3,\ H+E_1,\ -H-E_1-E_2,\ 2H+E_1+2E_2,\ E_4,\ldots,E_n)
\end{equation}
whose intersection matrix is $Q_3\oplus(-I_{n-3})$, where
\begin{equation}\label{eq:point-initial-chain}
 Q_3:=\begin{pmatrix}
 -1&0&0&0\\0&0&0&1\\0&0&-1&1\\0&1&1&-1
 \end{pmatrix}.
\end{equation}
Set
\[
 M:=\begin{pmatrix}1&0&0&1\\0&0&0&1\\1&1&0&0\\1&1&1&0\end{pmatrix},
 \qquad M^\transpose Q_3M=Q_3,
\]
and let $\Pi_m$, with $m=n-2$, be the matrix of the cyclic permutation $E_3\mapsto E_4\mapsto\cdots\mapsto E_n\mapsto E_3$, fixing $H,E_1,E_2$ (the identity when $m=1$). Then
\begin{equation}\label{eq:point-An}
 A_n:=(M\oplus I_{n-3})\Pi_m
\end{equation} is a nonnegative integral isometry. 

An explicit computation shows that its characteristic polynomial is
\begin{equation}\label{eq:point-determinant}
 \det(tI-A_n)=(t^3-t-1)(t^m-1)-t(t+1)=p_n(t)
\end{equation}
 which shows that $\rho(A_n)=\lambda_n$. 

\subsection{Nonnegative generators for \texorpdfstring{$O(1,2;\Z)$}{O(1,2;Z)}}
\label{sec:rank-three}
We choose nonnegative matrices that generate $O^+(1,2;\Z)$: they will be realized by the Kirby movies in Section~\ref{sec:X_2blocks}.
 This is the algebraic step that will allow us to realize every hyperbolic action on $H_2(X_2;\Z)$ by a sequence of Kirby movies and to prove Theorem~\ref{thm:universal-X2}.
Throughout this subsection, we fix the ordered basis $(U,V,F)$ in Equation~\eqref{eq:rank-three-basis}.

We use the following four matrices:
\begin{equation}
\begin{aligned}
B_1&=\begin{pmatrix}1&2&2\\0&1&0\\0&2&1\end{pmatrix},&
B_2&=\begin{pmatrix}2&1&2\\1&2&2\\2&2&3\end{pmatrix},&
S&=\begin{pmatrix}0&1&0\\1&0&0\\0&0&1\end{pmatrix},&B_3:=SB_1S=\begin{pmatrix}1&0&0\\2&1&2\\2&0&1\end{pmatrix}.
\end{aligned}
\label{eq:B123}
\end{equation}
They belong to $O^+(1,2;\Z)$, and $B_2$ is hyperbolic:
\[
 \det(tI-B_2)=(t-1)(t^2-6t+1),\qquad
 \rho(B_2)=3+2\sqrt2.
\]

We will show below that $B_1,B_2,S$ generate $O^+(1,2;\Z)$ as a group. Adding $-I$ then gives $O(1,2;\Z)$. Moreover, every infinite-order matrix in $O^+(1,2;\Z)$ is conjugate to a positive product of $B_1,B_2,B_3,S$.

\begin{theorem}
\label{thm:normal-form}
For every $A\in O(1,2;\Z)$ with $\rho(A)>1$, there is
$R\in O(1,2;\Z)$ such that
\begin{equation}
  RAR^{-1}=(-I)^\epsilon S^\delta B_{a_1}\cdots B_{a_k},
  \qquad
  \epsilon,\delta\in\{0,1\},\quad
  a_i\in\{1,2,3\},\quad k\ge1.
  \label{eq:positive-normal-form}
\end{equation}
\end{theorem}

Recall the reflections $a,b,c$ defined in Equation~\ref{eq:B2abc}. In the basis $(U,V,F)$, their matrices are
\begin{equation}\label{eq:abc}
 a=\diag(1,1,-1),\qquad b=S,\qquad
 c=\begin{pmatrix}
 1&2&-2\\
 0&1&0\\
 0&2&-1
 \end{pmatrix}.
\end{equation}
By Lemma~\ref{lem:point-smooth-group},
\[
 O^+(1,2;\Z)=\mathcal W_2
 =\left\langle a,b,c\ \middle|\
 a^2=b^2=c^2=(ab)^2=(bc)^4=1\right\rangle.
\]
Thus
\[
 O^+(1,2;\Z)=\Gamma_1*_{\Gamma_0}\Gamma_2,
 \qquad
 \Gamma_1:=\langle a,b\rangle,\quad
 \Gamma_2:=\langle b,c\rangle,\quad
 \Gamma_0:=\langle b\rangle,
\]
where $\Gamma_1,\Gamma_2,\Gamma_0$ have orders $4,8,2$, respectively.

Direct multiplication gives
\begin{equation}\label{eq:positive-letters}
 B_1=ca,\qquad B_2=(cbc)a,\qquad B_3=(bcb)a,\qquad S=b.
\end{equation}
Conversely,
\[
 c=B_2B_1^{-1}S,\qquad a=cB_1.
\]
Hence $B_1,B_2,S$ generate $O^+(1,2;\Z)$ as a group.
We next show that, after conjugacy, every infinite-order element can be written as a positive product of these matrices.

\begin{lemma}\label{lem:cyclic-positive}
Every infinite-order element of $O^+(1,2;\Z)$ is conjugate to
\[
 S^\delta B_{a_1}\cdots B_{a_k},
 \qquad
 \delta\in\{0,1\},\quad a_i\in\{1,2,3\},\quad k\ge1.
\]
\end{lemma}

\begin{proof}
Since both factors $\Gamma_1$ and $\Gamma_2$ are finite,
an infinite-order element cannot be conjugate into either factor.
The normal form theorem for amalgamated products therefore gives
a conjugate represented by a cyclically reduced word
\[
 h_1k_1\cdots h_mk_m,\qquad
 h_i\in\Gamma_2\setminus\Gamma_0,\quad
 k_i\in\Gamma_1\setminus\Gamma_0,\quad m\ge1;
\]
see \cite[I.\,\S1.3]{Serre1980}.

The two elements of $\Gamma_1\setminus\Gamma_0$ are $a$ and $ab$.
Moreover,
\[
 \Gamma_2
 =\Gamma_0\sqcup c\Gamma_0
  \sqcup(bcb)\Gamma_0\sqcup(cbc)\Gamma_0.
\]
Thus each $h_i$ can be written as $r_i b^{\eta_i}$, where
$r_i\in\{c,bcb,cbc\}$ and $\eta_i\in\{0,1\}$.
Since $ab=ba$, pairing this factor with
$k_i=ab^{\epsilon_i}$ gives
\[
 (r_i b^{\eta_i})(ab^{\epsilon_i})
 =r_i a\,b^{\eta_i+\epsilon_i}.
\]
Absorb the final power of $b$ into the next $\Gamma_2$-factor.
That factor remains outside $\Gamma_0$, so the same step applies successively. The resulting word has the form
\[
 (r_1a)\cdots(r_ma)b^\delta,\qquad \delta\in\{0,1\}.
\]
By \eqref{eq:positive-letters}, each $r_i a$ is one of
$B_1,B_2,B_3$. Conjugating by $b^\delta$ moves the final factor
to the beginning. Since $b=S$, this proves the lemma.
\end{proof}

\begin{proof}[Proof of Theorem~\ref{thm:normal-form}]
Choose $\epsilon\in\{0,1\}$ so that $(-I)^\epsilon A$ preserves the positive-cone component $\mathcal C_2^+$.
Then $(-I)^\epsilon A\in O^+(1,2;\Z)$ and
\[
 \rho\bigl((-I)^\epsilon A\bigr)=\rho(A)>1,
\]
so this element has infinite order.
Lemma~\ref{lem:cyclic-positive} gives $R\in O^+(1,2;\Z)$ such that
\[
 R\bigl((-I)^\epsilon A\bigr)R^{-1}
 =S^\delta B_{a_1}\cdots B_{a_k}.
\]
Since $-I$ is central, this is equivalent to
\eqref{eq:positive-normal-form}.
\end{proof}

\section{Handles, fitting, handle slides and Kirby movies}
\label{sec:kirby-fitting}

In this section, we recall handle decompositions, Shub--Sullivan fitting, and Kirby diagrams. We also show how a sequence of handle slides forming a closed Kirby movie corresponds to a diffeomorphism that preserves the handle filtration, and compute its geometric intersection matrix. Throughout the rest of the paper, $A\Subset B$ means that the closure of $A$ is a compact subset of $\Int B$.

\subsection{Handle decomposition and Shub--Sullivan fitting}
\label{sec:crossing-entropy}
For $0\le k\le 4$, an index $k$ handle in a manifold of dimension $4$ is an embedded $D^k_x\times D^{4-k}_y$, attached along $\partial D^k_x\times D^{4-k}_y$. For a handle $H_i^k$, we denote its core and cocore by $C_i^k=D^k\times\{0\}$ and $K_i^k=\{0\}\times D^{4-k}$.

A handle decomposition of a $4$-manifold $M$ gives a filtration
\[
 \varnothing=N_{-1}\subset N_0\subset\cdots\subset N_4=M,
\]
where $N_k$ is obtained from $N_{k-1}$ by attaching finitely many index $k$ handles disjointly along the boundary $\partial N_{k-1}$, then rounding the corners. Consecutive terms may coincide when the corresponding index is absent.

For a smooth manifold $Q$ with boundary, a collar of $\partial Q$ is a smooth embedding
$c\colon\partial Q\times[0,\varepsilon)\to Q$ with $c(x,0)=x$,
whose image is a neighborhood of $\partial Q$.

For a diffeomorphism $f$, we say that $f$ \emph{preserves the handle filtration} if $f(N_{i})\Subset N_{i}$ for each $0\le i\le 4$; we say that $f$ \emph{transversely preserves the handle filtration} if the cocores intersect the images of cores transversely among handles of the same index.
If $f$ transversely preserves the filtration, we take its \emph{geometric intersection matrix} to count the intersections between cocores and images of cores:
\[
 G_k(f)_{ij}=\#( K_i^k\cap f(C_j^k)).
\]

We use the following definition of fitting \cite[Definition~1.2, p.~116]{ShubSullivan1975}. In a handle $D^k\times D^{4-k}$, the disks $D^k\times\{y\}$ are its \emph{core disks}, and the disks $\{x\}\times D^{4-k}$ are its \emph{transverse disks}. The decomposition $\mathcal H$ is \emph{fitted} if each core disk contains every lower-dimensional core disk that it meets.

For a fitted handle decomposition, a diffeomorphism $g$ is \emph{fitted} if it preserves the filtration and, for any core disks $D_i^k,D_j^\ell, k\le \ell$,
\[
 D_i^k\cap g(D_j^\ell)\ne\varnothing\quad\Longrightarrow\quad D_i^k\subset g(D_j^\ell).
\]

Shub--Sullivan gave the following fitting construction in \cite[Theorem~1.1, p.~114]{ShubSullivan1975}.
\begin{theorem}[Shub--Sullivan fitting]\label{thm:shub-sullivan}
Fix a handle decomposition on a closed smooth manifold $M$, with filtration
\[
 \varnothing=N_{-1}\subset N_0\subset N_1\cdots\subset N_m=M.
\]
Let $f\colon M\to M$ be a smooth diffeomorphism that transversely preserves the filtration.

Then $f$ is smoothly isotopic to a fitted Smale diffeomorphism $g$ with the same geometric intersection matrices $G_k(f)$ and
\begin{equation}\label{eq:fitted-entropy}
 \htop(g)=\log\max\{1,\max_k\rho(G_k(f))\}.
\end{equation}
\end{theorem}

In fact, the dynamics of $g$ is completely encoded by the geometric intersection matrix. For each nonempty handle level, its maximal invariant set
\[
 \Lambda_k:=\bigcap_{n\in\mathbb Z}
     g^n(N_k\setminus\Int N_{k-1})
\]
is conjugate to a subshift of finite type given by the matrix $G_k(g)$.


\subsection{Special decomposition and Kirby diagrams}
\label{sec:presentations}
A \emph{special handle decomposition} of a closed oriented smooth $4$-manifold has one $0$-handle, $r$ $2$-handles, and one $4$-handle:
\begin{equation}
 M=N_0\cup H_1^2\cup\cdots\cup H_r^2\cup H_1^4,
 \qquad N_0=B^4,\qquad H_i^2=D_x^2\times D_y^2.
 \label{eq:special-presentation}
\end{equation}
 We use the cores $C_i^2$ and cocores $K_i^2$ as in Section~\ref{sec:crossing-entropy}.

The attaching map of $H_i^2$ identifies $\partial D_x^2\times D_y^2$ with a tubular neighborhood of the attaching knot $C_i^2\cap \partial N_0=L_i\subset S^3$. Its framing $\mathsf f_i$ is the homotopy class of the resulting normal trivialization, recorded by $\operatorname{lk}(L_i,L_i^+)$, where $L_i^+$ is a parallel in that trivialization. 
A \emph{Kirby diagram} is the attaching link $L=L_1\sqcup\cdots\sqcup L_r$, with framing coefficients.

For $n\ge2$, the standard Kirby diagram of $X_n=\CP^2\#n\cP^{\,2}$ is the unlink consisting of one $+1$-framed unknot and $n$ $-1$-framed unknots:
\begin{center}
\begin{tikzpicture}[x=1.15cm,y=1.15cm,baseline=-.5ex]
 \draw (0,0) circle[radius=.38];
 \node at (0,.67) {$+1$};
 \node at (0,-.67) {$H$};
 \draw (1.8,0) circle[radius=.38];
 \node at (1.8,.67) {$-1$};
 \node at (1.8,-.67) {$E_1$};
 \node at (3,0) {$\cdots$};
 \draw (4.2,0) circle[radius=.38];
 \node at (4.2,.67) {$-1$};
 \node at (4.2,-.67) {$E_n$};
\end{tikzpicture}
\end{center}
The labels below mark the corresponding homology classes of the cores. 

Conversely, given a framed link $L$, we can build a $0/2$-handlebody $N_2(L)$ by attaching $2$-handles along $L$ in the boundary of $B^4$. When $\partial N_2(L)\cong S^3$, capping by a $4$-handle gives a closed manifold $M(L)$. The oriented diffeomorphism type is independent of the capping, since every orientation-preserving diffeomorphism of $S^3$ extends over $D^4$ \cite{Cerf1968}.
A special handle decomposition with Kirby diagram $L$ identifies $M$ with $M(L)$.

For the core disks $C_i^2(L)$ in $M(L)$, capping $C_i^2(L)$ by a $2$-chain in $B^4$ gives the \emph{core basis} $\{C_i^2(L)\}$ of $H_2(M(L);\Z)$. We write $A_2(f)$ for the matrix of $f_{*2}$ in this basis (acting on columns).

\subsection{Handle slides and Kirby moves}
\label{subsec:slides-movies}

Let $D_1,D_2$ be disjoint oriented disks and let $b$ be an embedded band
joining arcs of their boundaries, with its interior disjoint from both disks.
Assume the orientations extend across the band. Their band sum
$D_1\natural_bD_2$ is the disk obtained from $D_1\cup b\cup D_2$
by smoothing the corners; its boundary is the band sum of the boundary curves.

\begin{figure}[htbp]
\centering
\includegraphics[width=\textwidth]{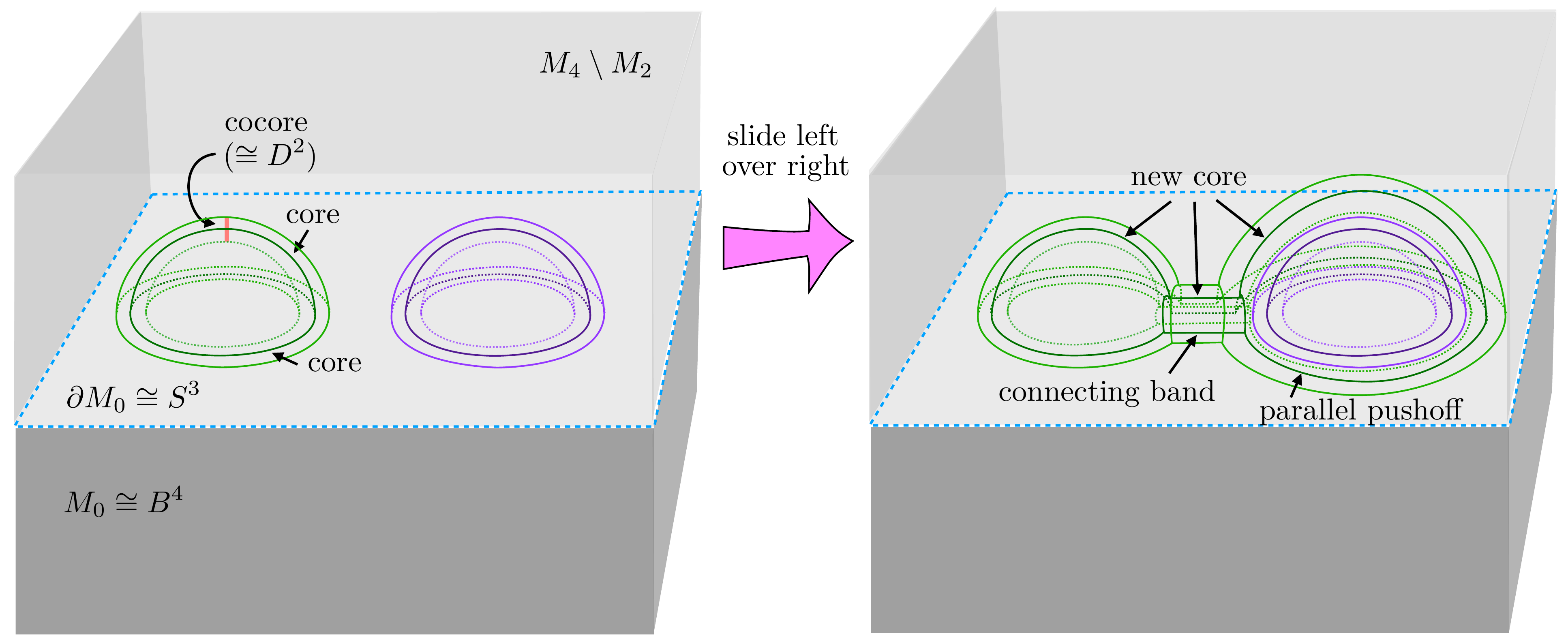}
\caption{Sliding the left handle over the right.
The new dark green core joins the first core to a disjoint framed parallel of the entire second core; the purple handle core remains the same.}
\label{fig:framed-core}
\end{figure}

A \emph{handle slide} changes a special handle decomposition of $M$ as follows. Starting from a special handle decomposition, sliding $H_i^2$ over $H_j^2,\;i\ne j$ gives a new handle decomposition which replaces the handle $H_i^2$ with a handle given by adding a connecting band, disjoint from all other handles, that attaches to an isotoped copy of $H^2_j$ with the same or opposite orientation. This gives a new special handle decomposition of the same $M$ as shown in Figure~\ref{fig:framed-core}.

\begin{figure}
    \centering
\includegraphics[width=0.8\linewidth]{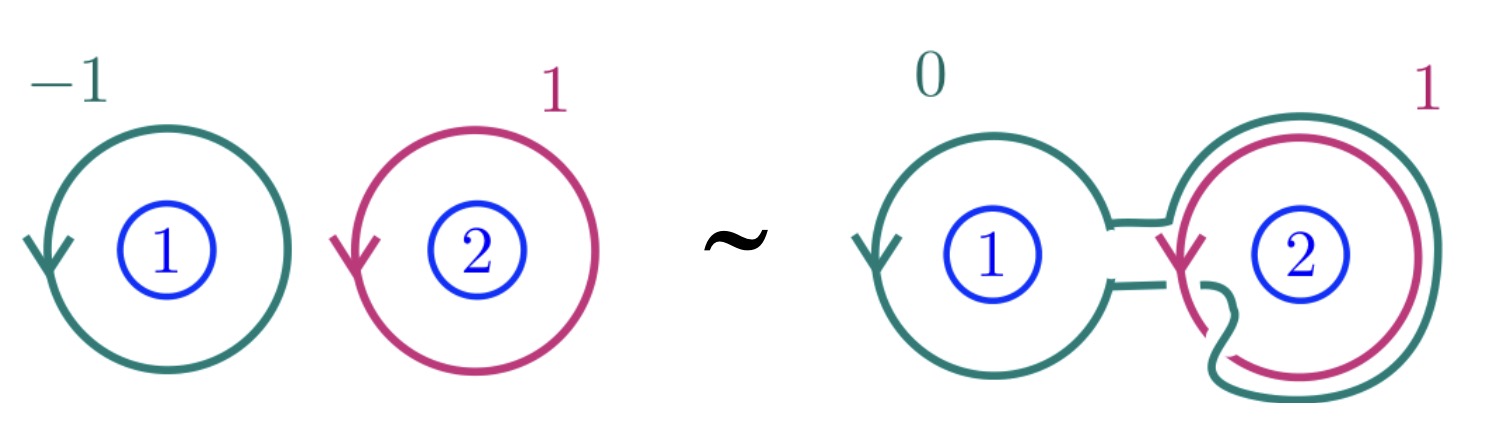}
    \caption{A Kirby move.}
    \label{fig:kirbymove}
\end{figure}

In a corresponding Kirby diagram, the slide is represented by the following \emph{Kirby move} \cite[Chapter~I, \S4]{Kirby1989}: replace $L_i$ by its band sum with a framed parallel of $\epsilon L_j$, where $\epsilon\in\{1,-1\}$. The framing on this new component is given by $ \mathsf f_i'=\mathsf  f_i+\mathsf  f_j+2\epsilon\,\operatorname{lk}(L_i,L_j)$, and the other components are unchanged. Denote this move by a \emph{slide word} $s=i/j$ or $s=i/{-j}$. See Figure~\ref{fig:kirbymove} for an example.

If $L'$ is obtained from $L$ by $s$, the new $i$th core follows $C_i^2(L)\natural_b(\epsilon\widetilde C_j^2(L))$, where $\widetilde C_j^2(L)$ is a disjoint framed parallel of $C_j^2(L)$; the other cores are unchanged.
The handle-slide construction gives a comparison diffeomorphism from the new special decomposition to the old one,
\begin{equation}
 \Phi_s\colon N_2(L')\longrightarrow N_2(L),
 \label{eq:slide-comparison}
\end{equation}
which acts on the core basis by
\begin{equation}\label{e=homointersection}
 (\Phi_s)_*[C_i^2(L')]=[C_i^2(L)]+\epsilon[C_j^2(L)],\qquad
 (\Phi_s)_*[C_\ell^2(L')]=[C_\ell^2(L)]\quad(\ell\ne i).
\end{equation}
Thus its homology matrix is $I_r+\epsilon e_{ji}$, where $e_{ji}$ is the matrix unit in row $j$, column $i$.

\subsection{Closed Kirby movie}
\label{subsec:closed-movies}

A \emph{Kirby movie} is a sequence of Kirby moves and ambient isotopies of links. It is \emph{closed} if its initial and final framed links are ambiently isotopic (after forgetting their markings). We retain labels and orientations to track the components and their corresponding cores, but the closing isotopy need not preserve this information.

\begin{definition}
\label{def:closed-word}
A \emph{closed Kirby movie} is a tuple
$\omega=(s_1,\ldots,s_m;\kappa)$, with $m\ge1$, with the following data:
\begin{enumerate}
\item marked framed links $L_0,\ldots,L_m$ given by slides $s_k\colon L_{k-1}\to L_k$;
\item an ambient isotopy $\kappa_t$ of $S^3$, with
$\kappa_0=\id$ and $\kappa_1(L_0)=L_m$ as unoriented, unlabeled framed links.
\end{enumerate}
 The closing isotopy determines a permutation $\pi$ and signs $\eta_j\in\{1,-1\}$ by $\kappa_1(L_{0,j})=\eta_jL_{m,\pi(j)}$ as oriented knots.
The word is \emph{positive} if all slide signs and all $\eta_j$ are $+1$.
\end{definition}

The ambient isotopy $L_0\to L_m$ extends over the handles to a diffeomorphism $K_\kappa\colon N_2(L_0)\to N_2(L_m)$ with
\[
 K_\kappa(N_0(L_0))= N_0(L_m),\qquad
 K_\kappa(C_j^2(L_0))=\eta_j C_{\pi(j)}^2(L_m).
\]
Thus the composition of slides and isotopy
\[
 F_\omega|_{N_2(L_0)}
 :=\Phi_{s_1}\circ\cdots\circ\Phi_{s_m}\circ K_\kappa
\]
is a self-diffeomorphism of $N_2(L_0)$. Extending it over the $4$-handle using \cite{Cerf1968} gives a map $F_\omega\colon M\to M$ which is called a \emph{realization} of the closed Kirby movie $\omega$.

If $s_k=i_k/\epsilon_k j_k$, let
\[
 T_k:=I_r+\epsilon_k e_{j_k i_k},\qquad
 P_{ij}:=\eta_j\delta_{i,\pi(j)}.
\]
By \eqref{e=homointersection}, the homology action of $F_\omega$ is
\[
 A_2(F_\omega)=T_1\cdots T_mP.
\]

\subsection{Geometric intersections}
\label{subsec:geometric-intersections}
We now adjust the new handles slightly so that a realization transversely preserves the handle filtration and its geometric intersection matrix can be read from the movie.
If $f$ preserves a special handle filtration, then we automatically have $G_0(f)=G_4(f)=(1)$. Thus we only need to compute the geometric intersection matrix of index $2$:
\begin{equation}
 G_2(f)_{ij}=\#\bigl(f(C_j^2)\cap K_i^2\bigr).
 \label{eq:G2}
\end{equation}

For a matrix $A=(A_{ij})$, write $|A|:=(|A_{ij}|)$
for its entrywise absolute value.

\begin{proposition}
\label{prop:kirby-geometric}
Suppose $\omega=(s_1,\ldots,s_m;\kappa)$ gives a closed Kirby movie on a special handle decomposition. Then there exists a diffeomorphism $f_\omega$ isotopic to the realization $F_\omega$ such that $f_\omega$ transversely preserves the handle filtration and
\begin{equation}
 G_2(f_\omega)=|T_1|\cdots |T_m|\cdot|P|.
 \label{eq:closed-word-products}
\end{equation} 
For a positive word, this gives $G_2(f_\omega)=A_2(f_\omega).$
\end{proposition}

The construction uses the following adjusted comparisons from $N_2(L^\prime)$ into the interior of $N_2(L)$ to make the resulting map preserve the handle filtration.

\begin{figure}[htbp]
\centering
\includegraphics[width=\textwidth]{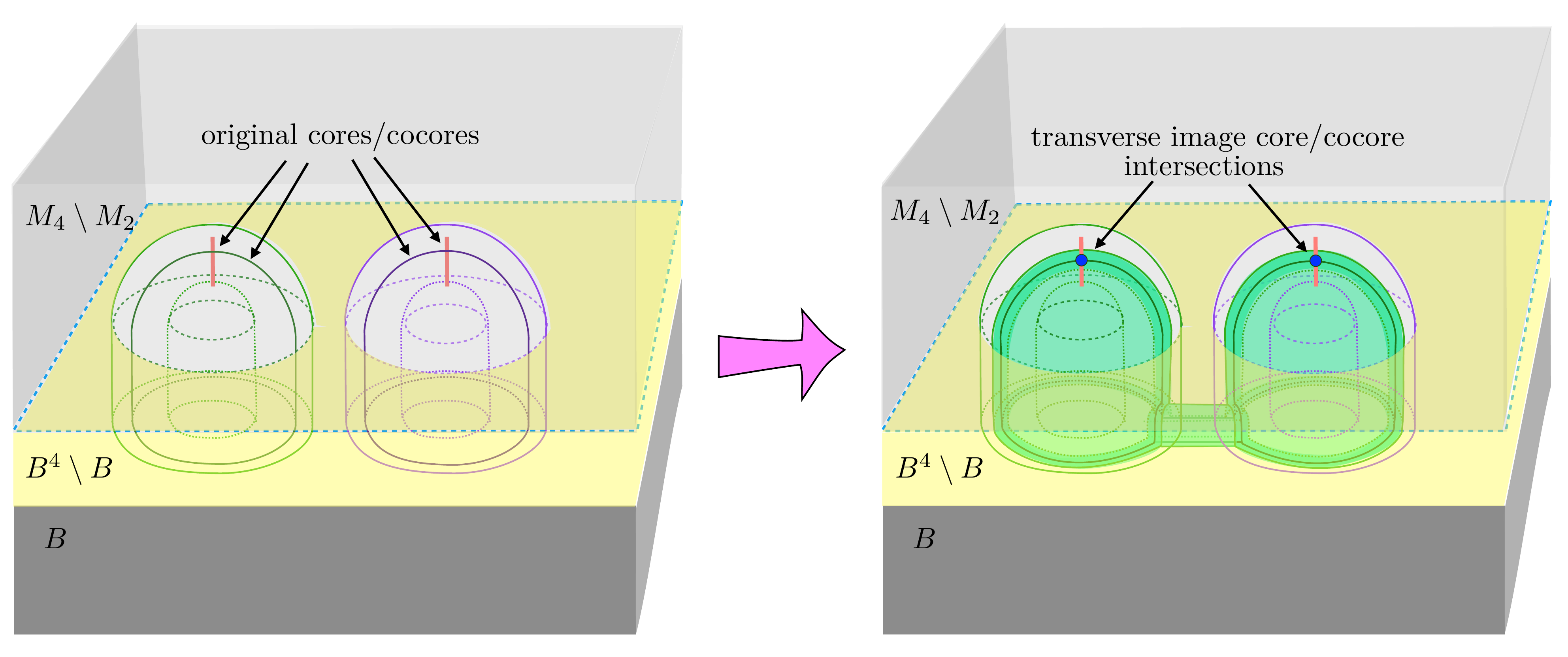}
\caption{Adjusting the handle slide.}
\label{fig:adjusted-slide}
\end{figure}

\medskip\noindent\textbf{Adjusted slides.}
See Figure~\ref{fig:adjusted-slide} for an illustration.

For each special handle decomposition, choose a concentric ball $B\Subset N_0=B^4$. Extend each attaching neighborhood radially across $N_0\setminus\Int B$ to $\partial B$.
Joining these product collars to $H_i^2$ gives extended handles $\widehat H_i^2$ and extended cores $\widehat C_i^2$, with the same cocores. 

Let $\Phi_s:N_2(L^\prime)\to N_2(L)$ be the comparison map of a handle slide. Take an isotopy $a_t$ of $M(L')\supset N_2(L')$ such that
\[
 a_0=\id,\qquad a_1(N_0(L'))=B(L'),\qquad
 a_1(C_\ell^2(L'))=\widehat C_\ell^2(L'),\qquad a_1(N_2(L^\prime))\Subset N_2(L^\prime).
\]
It moves the attaching boundary radially inward and each two-handle into its corresponding extended handle, contracting in the cocore direction. The adjusted comparison $\psi_s:=\Phi_s\circ a_1$ therefore satisfies $\psi_s(N_0(L^\prime))\Subset N_0(L)$ and $\psi_s(N_2(L^\prime))\Subset N_2(L)$. 

By our construction, the intersection counts between images of cores and cocores are unchanged.

\begin{proof}[Proof of Proposition~\ref{prop:kirby-geometric}]
Choose the adjusted handle slides inductively and let
\[
 \Psi_0=\id,\qquad
 \Psi_k=\psi_{s_1}\circ\cdots\circ\psi_{s_k},\qquad \qquad
 G^{(k)}_{a\ell}
 :=\#\bigl(K_a^2(L_0)\cap\Psi_k(C_\ell^2(L_k))\bigr).
\]
By our construction of the handle slides, all intersections are between cocores of $N_2(L_0)$ and local core disks of $N_2(L_0)$, hence transverse, and the images of all connecting bands lie in $N_0(L_0)$.
We inductively show that $G^{(k)}=|T_1|\cdots|T_k|$. Initially this holds with $G^{(0)}=I_r$.

Suppose it holds through step $k-1$. Extending the cores of $L_{k-1}$ via $a_1$ only adds annuli whose images under $\Psi_{k-1}$ lie in $N_0(L_0)$, so the cocore crossings are unchanged.
For the slide $s_k=i_k/\epsilon_k j_k$, the image of the slide band lies in
\[
 \Psi_{k-1}(N_0(L_{k-1}))\subset N_0(L_0)
\]
and therefore misses all cocores.
Consequently, the new $i_k$th image core has precisely the crossings of the previous $i_k$th and $j_k$th image cores combined. All other crossing counts are unchanged. Thus
\begin{equation}\label{eq:crossing-induction}
 G^{(k)}=G^{(k-1)}|T_k|,
\end{equation}
as right multiplication by $|T_k|=I_r+e_{j_ki_k}$ adds column $j_k$ to column $i_k$.
This completes the induction and proves that $G^{(m)}=|T_1|\cdots|T_m|$.

Each adjusted comparison is isotopic through embeddings to the prescribed comparison map. Composing these isotopies gives an isotopy from $F_\omega|_{N_2(L_0)}$ to $\Psi_m\circ K_\kappa$.
By isotopy extension, there is a diffeomorphism $f_\omega$ of $M$, isotopic to $F_\omega$, such that
\[
 f_\omega|_{N_2(L_0)}=\Psi_m\circ K_\kappa.
\]
Since the adjusted comparisons send both filtration levels into their interiors and $K_\kappa$ preserves the corresponding levels,
\[
 f_\omega(N_0)\Subset N_0,\qquad
 f_\omega(N_2)\Subset N_2.
\]
All intersections of $\Psi_m$ are locally between cocores and core disks, while $K_\kappa$ simply permutes the core disks. Thus $f_\omega$ transversely preserves the special handle filtration.

The closing map permutes the source cores according to $\pi$, while the signs $\eta_j$ do not affect the counts. Hence we have
\[
 G_2(f_\omega)
 =G^{(m)}|P|
 =|T_1|\cdots|T_m||P|.
\]
For a positive word, $|T_k|=T_k$ and $|P|=P$, so we have
\[
 G_2(f_\omega)
 =T_1\cdots T_mP
 =A_2(F_\omega)
 =A_2(f_\omega).
\]
\end{proof}

Applying Shub--Sullivan fitting gives a representative whose topological entropy is given by the growth of the geometric matrix.
\begin{corollary}
\label{cor:kirby-fitting}
Let $f_\omega$ be the realization in Proposition~\ref{prop:kirby-geometric}.
If $\rho(G_2(f_\omega))=\rho(A_2(f_\omega))>1$, then $f_\omega$ is smoothly isotopic to a fitted Smale diffeomorphism $g_\omega$ satisfying
\[
 \htop(g_\omega)=\log\rho(A_2(f_\omega))=\hhom(g_\omega)
\]
and minimizing entropy in its homotopy class.
In particular, the conclusion holds for every positive word $\omega$ with $\rho(A_2(f_\omega))>1$.

If a diffeomorphism $q$ induces $R$ on $H_2(M;\Z)$, then $q^{-1}g_\omega q$ is a fitted entropy minimizer for the homology class $R^{-1}A_2(f_\omega)R$, with the handle decomposition transported by $q^{-1}$.
\end{corollary}

\begin{proof}
By Proposition~\ref{prop:kirby-geometric}, $f_\omega$ satisfies the fitting hypotheses with geometric matrix $G_2(f_\omega)$ in degree $2$. The matrices in degrees $0$ and $4$ are $(1)$, and there are no handles of indices $1$ and $3$. Theorem~\ref{thm:shub-sullivan} therefore gives
$\htop(g_\omega)=\log\rho(G_2(f_\omega))=\log\rho(A_2(f_\omega))$.
Only homology in degrees $0,2,4$ is nonzero, and the actions in degrees $0$ and $4$ have spectral radius one, so this agrees with $\hhom(g_\omega)$. Yomdin's inequality shows that it minimizes entropy among diffeomorphisms with the same homology action. 
For every positive word, we have $G_2(f_\omega)=A_2(f_\omega)$, so the conclusion holds. 

Smooth conjugacy preserves entropy and transports the fitted handle structure, proving the last assertion.
\end{proof}

\section{Closed Kirby movies on \texorpdfstring{$X_2$}{X2}}
\label{sec:X_2blocks}

We now prove Theorem~\ref{thm:universal-X2}. By Theorem~\ref{thm:normal-form}, every hyperbolic homology action on $X_2$ is conjugate to $(-I_3)^\epsilon S^\delta B_{a_1}\cdots B_{a_k}$. In view of Corollary~\ref{cor:kirby-fitting}, it suffices to realize each $B_i$ by a positive closed Kirby movie and to realize $S$ and $-I_3$ by symmetries preserving the cores and cocores as sets.

We say that a component of a link in $S^3$ is \emph{split}
if it lies in a $3$-ball disjoint from the remaining components.
For the special handle decomposition of $X_2$, we use the Hopf presentation: a zero-framed Hopf pair $(1,2)=(U,V)$ and a split $(-1)$-framed unknot $3=F$, which corresponds to the basis of $H_2(X_2;\Z)$ given in Equation~\eqref{eq:rank-three-basis}. Denote $\E_{ij}=I_3+e_{ij}$. 

\subsection{The movie for \texorpdfstring{$B_1$}{B1}}
\begin{figure}[!htbp]
\centering
\includegraphics[width=\linewidth,height=.74\textwidth,keepaspectratio]{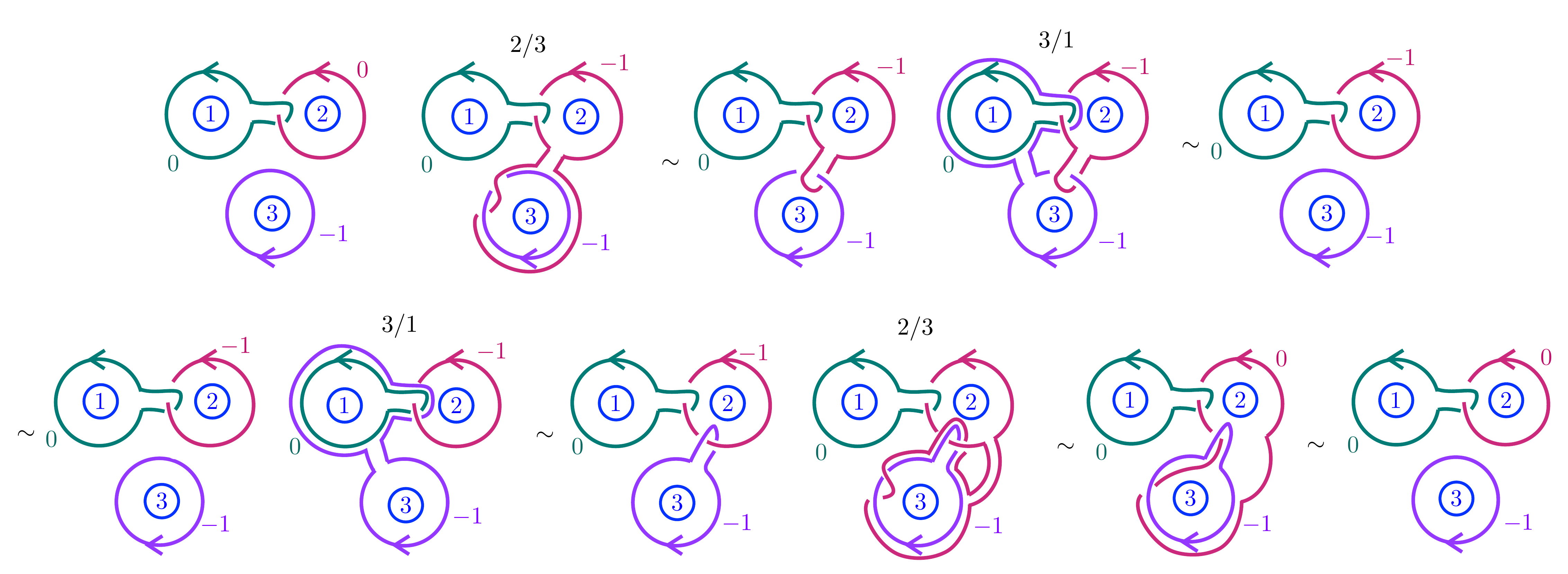}
\caption{Closed Kirby movie for $B_1$.}
\label{fig:B1-half}
\end{figure}

Figure~\ref{fig:B1-half} gives a closed Kirby movie with positive word
\[
 \omega_1:\quad 2/3,\quad3/1,\quad3/1,\quad2/3.
\]
Let $f_{\omega_1}$ be the corresponding diffeomorphism given by Proposition~\ref{prop:kirby-geometric}. The four slides give
\begin{equation}\label{eq:B1-product}
 A_2(f_{\omega_1})=G_2(f_{\omega_1})=\E_{32}\E_{13}^{2}\E_{32}
=\begin{pmatrix}1&2&2\\0&1&0\\0&2&1\end{pmatrix}=B_1.
\end{equation}

\subsection{The movie for \texorpdfstring{$B_2$}{B2}}
\begin{figure}[!htbp]
\centering
\includegraphics[width=\linewidth,height=.76\textheight,keepaspectratio]{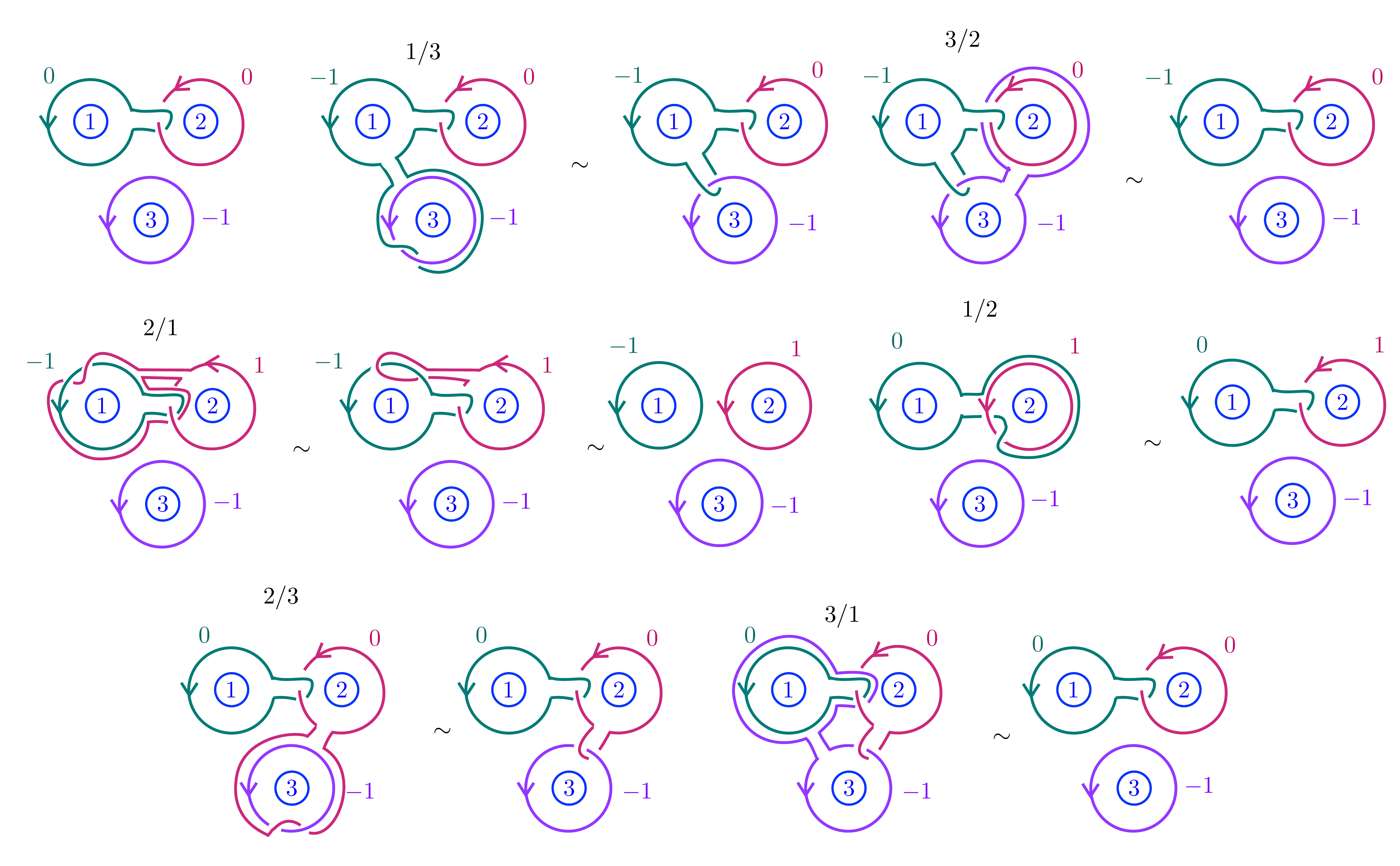}
\caption{Closed Kirby movie for $B_2$.}
\label{fig:B2-movie}
\label{fig:six-2}
\label{fig:six-1}
\end{figure}

Figure~\ref{fig:B2-movie} gives the positive closed Kirby movie
\[
 \omega_2:\quad1/3,\quad3/2,\quad2/1,\quad1/2,\quad2/3,\quad3/1.
\]
Proposition~\ref{prop:kirby-geometric}
gives
\begin{equation}\label{eq:B2-product}
 A_2(f_{\omega_2})=G_2(f_{\omega_2})
 =T_1\cdots T_6
 =\begin{pmatrix}2&1&2\\1&2&2\\2&2&3\end{pmatrix}=B_2.
\end{equation}

\subsection{The movie for \texorpdfstring{$B_3$}{B3}}
\begin{figure}[!htbp]
\centering
\includegraphics[width=.88\textwidth,height=.82\textheight,keepaspectratio]{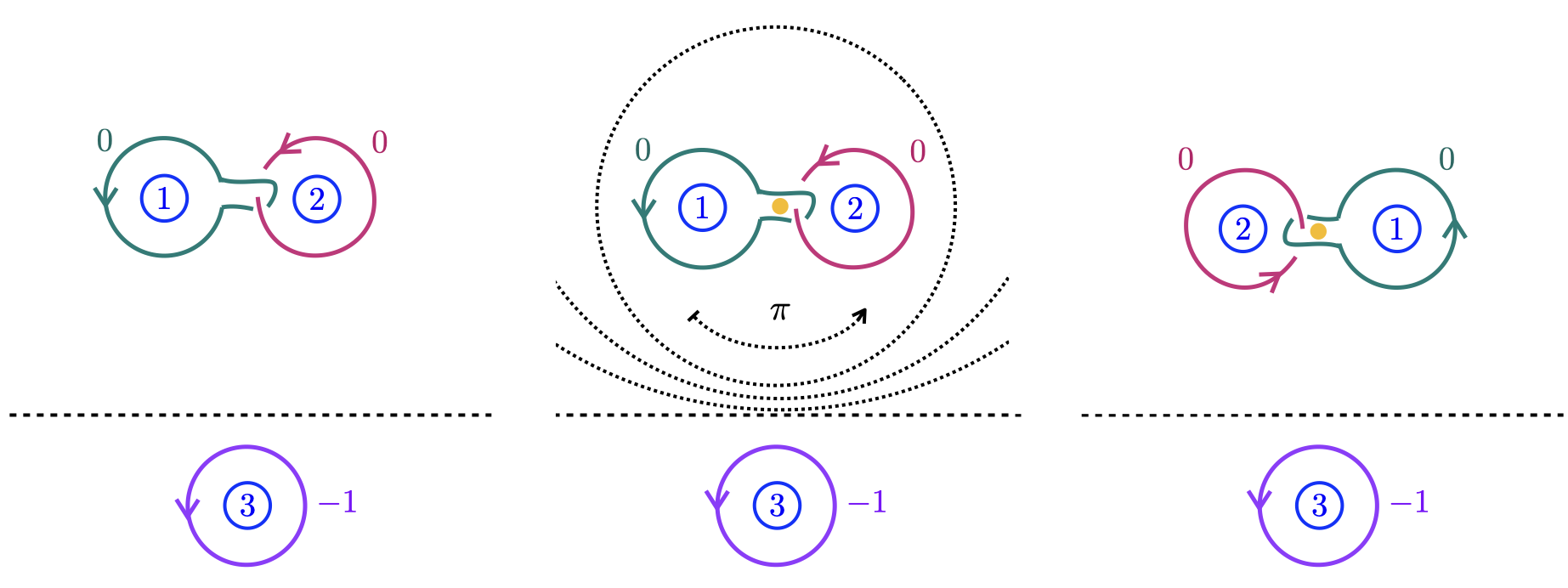}
\caption{The Hopf interchange $\sigma$, carrying the two oriented
Hopf components to one another and fixing the split negative handle.}
\label{fig:hopf-interchange}
\end{figure}

The Hopf interchange $\sigma$ exchanges the oriented cores and cocores of handles $1,2$ and fixes handle $3$. It preserves $N_0$ and $N_2$ and has $A_2(\sigma)=G_2(\sigma)=S$. It is induced by interchanging the coordinates of $B^4\subset\mathbb C^2$
and extending over the handles, with the split unknot chosen invariant. See Figure~\ref{fig:hopf-interchange}.

\begin{figure}[!htbp]
\centering
\includegraphics[width=\linewidth]{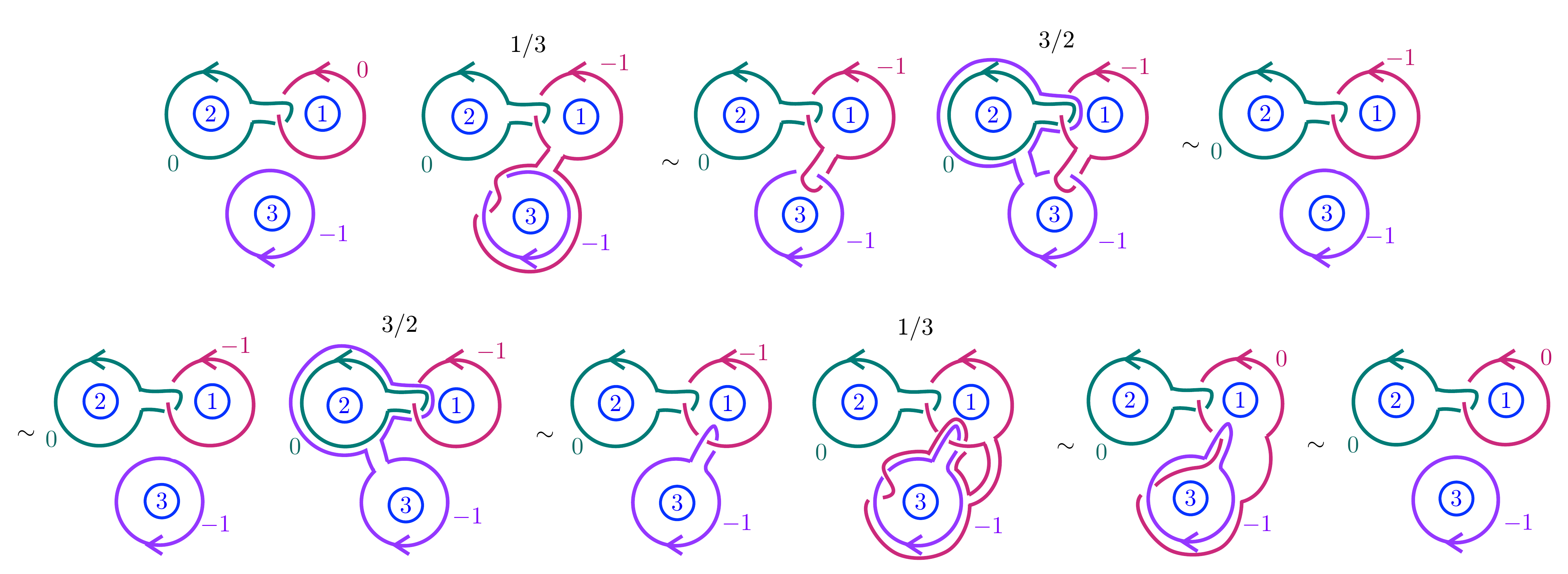}
\caption{Closed Kirby movie for $B_3$, obtained from the one for $B_1$ by interchanging labels $1$ and $2$.}
\label{fig:B3-movie}
\end{figure}

Transporting the bands and isotopies of $\omega_1$ by $\sigma$ gives the positive closed movie
\[
 \omega_3:\quad1/3,\quad3/2,\quad3/2,\quad1/3,
\]
shown in Figure~\ref{fig:B3-movie}. Proposition~\ref{prop:kirby-geometric} gives
\[
\begin{aligned}
 A_2(f_{\omega_3})=G_2(f_{\omega_3})
 &=\begin{pmatrix}1&0&0\\2&1&2\\2&0&1\end{pmatrix}=SB_1S=B_3.
\end{aligned}
\]

\subsection{The symmetry realizing $-I$ and the proof of Theorem~\ref{thm:universal-X2}}

We also use the following symmetry $\jmath$ on $X_2$. Choose the Hopf diagram to be invariant under complex conjugation on $B^4\subset\mathbb C^2$. Complex conjugation reverses the orientation of each component. With equivariant framed attaching maps, conjugation extends over each $2$-handle as $(z,w)\mapsto(\overline z,\overline w)$, and then over the $4$-handle by \cite{Cerf1968}.

The resulting diffeomorphism $\jmath$ preserves $N_0,N_2$ and each core and cocore as a set, with
\[
 A_2(\jmath)=-I_3,\qquad G_2(\jmath)=I_3.
\]
Thus, if $f$ transversely preserves the filtration, so does $\jmath\circ f$, and $A_2(\jmath\circ f)=-A_2(f)$ while $G_2(\jmath\circ f)=G_2(f)$.

\begin{proof}[Proof of Theorem~\ref{thm:universal-X2}]
Let $f\colon X_2\to X_2$ be homologically hyperbolic. Put $A:=A_2(f)$. By Theorem~\ref{thm:normal-form}, there is $R\in O(1,2;\Z)$ such that
\[
 RA_2(f)R^{-1}=(-I_3)^\epsilon S^\delta B_{a_1}\cdots B_{a_k}.
\]
Concatenate $\omega_{a_1},\ldots,\omega_{a_k}$ in this order to obtain a positive closed movie $\omega$.
Proposition~\ref{prop:kirby-geometric} gives an adjusted realization with $A_2(f_\omega)=G_2(f_\omega)=B_{a_1}\cdots B_{a_k}$.

Since $\sigma$ permutes the cores and cocores and $\jmath$ preserves them as sets, $\jmath^\epsilon\sigma^\delta f_\omega$ still transversely preserves the filtration, with
\[
 \begin{aligned}
 A_2(\jmath^\epsilon\sigma^\delta f_\omega)
   &=(-I_3)^\epsilon S^\delta B_{a_1}\cdots B_{a_k}=RAR^{-1},\\
 G_2(\jmath^\epsilon\sigma^\delta f_\omega)
   &=S^\delta B_{a_1}\cdots B_{a_k}=(-I_3)^\epsilon RAR^{-1}.
 \end{aligned}
\]
Both matrices have spectral radius $\rho(A)>1$. Theorem~\ref{thm:shub-sullivan} therefore gives an isotopic fitted Smale diffeomorphism $g'$ with $\htop(g')=\log\rho(A)$.

Every matrix in $O(1,2;\Z)$ is realized by a diffeomorphism by Lemma~\ref{lem:point-smooth-group}, so there is a diffeomorphism $q$ with $A_2(q)=R$. Then $g=q^{-1}g'q$ is fitted with respect to the decomposition transported by $q^{-1}$, satisfies $A_2(g)=A$, and has the same entropy.
The diffeomorphism $f^{-1}g$ acts trivially on $H_2$ and has trivial normal invariant, so it is homotopic to the identity by \cite[Theorem~5.2]{CochranHabegger1990}. Thus $g$ is homotopic to $f$, and Yomdin's inequality gives minimality in that homotopy class.
\end{proof}

\section{Fitted minimizers from two to nine blowups}
\label{sec:X_nmovies}
For $3\le n\le 9$, we now realize the nonnegative matrices $A_n$ of Section~\ref{subsec:nonnegative-minimizers} that realize $\eta_H(X_n)$ by positive closed Kirby movies and prove Theorem~\ref{thm:global-minima}.

\subsection{The three-slide movie}
\label{subsec:three-slide-closure}
Start with the Hopf presentation of $X_3$, which is the $X_2$ presentation $(U,V,F)$ used above, together with an additional $-1$-framed unknot for the class $E_3$. Sliding $V$ over $F$ gives a special handle decomposition whose core basis consists of the classes in Equation~\eqref{eq:basisxn}:
\[
 (E_3,U,-F,V+F)=\mathcal E_3.
\]

\begin{figure}[!htbp]
\centering
\includegraphics[width=\linewidth]{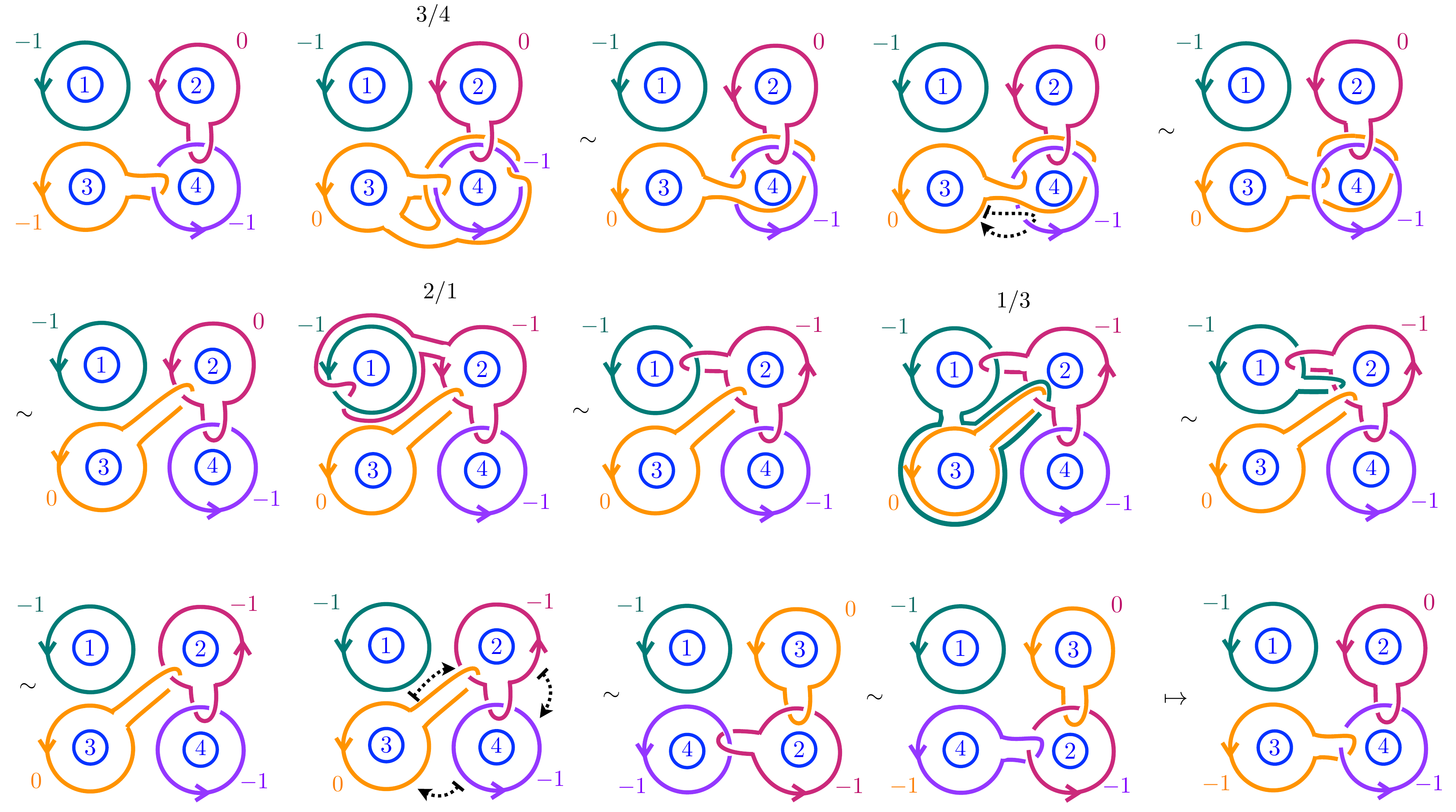}
\caption{The positive closed movie $\omega^{(3)}$ on $X_3$ with final relabeling.}
\label{fig:fourhandles}
\end{figure}

Its Kirby diagram is the initial diagram of Figure~\ref{fig:fourhandles}.

Figure~\ref{fig:fourhandles} gives a closed positive Kirby movie $\omega^{(3)}$:
\[
 3/4,\qquad2/1,\qquad1/3
\]
whose closing isotopy preserves orientations
and has permutation $\pi=(2\,3\,4)$. 

Proposition~\ref{prop:kirby-geometric} therefore gives
\begin{equation}\label{eq:point-M}
 A_2(f_{\omega^{(3)}})=G_2(f_{\omega^{(3)}})=T_1T_2T_3P
 =\begin{pmatrix}1&0&0&1\\0&0&0&1\\1&1&0&0\\1&1&1&0\end{pmatrix}=M.
\end{equation}

\subsection{Additional handles and the minimum}
\label{subsec:point-spectators}
For $n\ge3$, add $n-3$ split $(-1)$-framed unknots, with core classes $E_4,\ldots,E_n$, outside the three-slide movie. 
Together with the unknot labeled $1$, corresponding to the class $E_3$, these are the $n-2$ isolated $-1$-framed unknots. 

Perform the same three slides $3/4,2/1,1/3$, with the additional handles fixed. Precompose the original closing isotopy, whose matrix is $P\oplus I_{n-3}$, with a symmetry cycling $E_3\mapsto E_4\mapsto\cdots\mapsto E_n\mapsto E_3$. With $m=n-2$ and $\Pi_m$ as in Section~\ref{subsec:nonnegative-minimizers}, the resulting closing matrix of the final isotopy is $(P\oplus I_{n-3})\Pi_m$.

The resulting positive closed movie $\omega^{(n)}$ therefore has homology and geometric intersection matrices
\[
 A_2(f_{\omega^{(n)}})=G_2(f_{\omega^{(n)}})
 =(M\oplus I_{n-3})\Pi_m=A_n
\] by Proposition~\ref{prop:kirby-geometric}.

These constructions give a proof of Theorem~\ref{thm:global-minima}. 
\begin{proof}[Proof of Theorem~\ref{thm:global-minima}]
For $n=2$, Proposition~\ref{prop:homological-minima} provides a diffeomorphism whose homological entropy is $\eta_H(X_2)$; Theorem~\ref{thm:universal-X2} gives a homotopic fitted Smale diffeomorphism attaining this value.

For $3\le n\le9$, apply Corollary~\ref{cor:kirby-fitting} to the closed movie $\omega^{(n)}$. Since $A_2(f_{\omega^{(n)}})=G_2(f_{\omega^{(n)}})=A_n$ and $\rho(A_n)=\lambda_n>1$, it gives a fitted Smale diffeomorphism $g_n$ with
\[
\htop(g_n)=\hhom(g_n)=\log\lambda_n=\eta_H(X_n).
\]
Together with Yomdin's inequality $\mu_H(X_n)\ge\eta_H(X_n)$, this proves the theorem.
\end{proof}

\section{Fitted entropy minimizers from ten blowups onward}
\label{sec:10blup}

The construction of Section~\ref{sec:X_nmovies} works for every $n\ge3$, but for $n\ge10$ its entropy $\log\lambda_n$ exceeds the minimum $\log\lambda_{\mathrm Le}$. We now give a different construction attaining this minimum. We first translate fitting with respect to a handle decomposition into fitting with respect to a Morse--Smale vector field, so we only need to construct a Morse--Smale vector field $X$ on $X_n$ and a diffeomorphism $g$ preserving the levels of $X$, with a geometric intersection matrix whose spectral radius equals Lehmer's number.

Recall that Lehmer's number is realized at the homological level by the Coxeter element $C_{10}$ from Equation~\ref{eq:lehmer-coxeter-representative}. We choose an appropriate complex structure on $X_n$ and take complex spheres in the homology classes that appear in $C_{10}$ and denote by $W$ a tubular neighborhood of these spheres. Let $F\subset W$ be the real part of $W$, which is topologically a genus $5$ surface with one boundary component. We first realize Lehmer's number by a product of Dehn twists on the surface $F$. Next we extend this product of twists on $F$, via the open book construction, to a diffeomorphism of $W$ that is the identity near $\partial W$.

To choose a suitable Morse--Smale vector field, we first define it on $F$, then extend it to $W$ by adding a ``radial direction'', and finally extend it to $X_n$ using the topology. 

\subsection{Morse--Smale fields and the fitting criterion}
\label{subsec:morse-smale-fitting}

We next give a criterion for a diffeomorphism to be smoothly isotopic to a fitted Smale diffeomorphism whose entropy is determined by intersections between stable manifolds and images of unstable manifolds of a Morse--Smale vector field. We will use this criterion to construct the entropy minimizers on $X_n$ for $n\ge10$. The argument combines the Morse handle construction with the fitting theorem of Shub and Sullivan \cite[Section~1, Theorem~1.1]{ShubSullivan1975}.

A \emph{negative gradient-like field} $X$ for a Morse function $G$ satisfies $dG(X)<0$ away from its critical points and has the standard descending linear form near each critical point. On a manifold with boundary, we further assume that $X$ is strictly inward-pointing on the boundary. Denote the flow generated by $X$ by $\Phi_t$. On a compact manifold with boundary, the inward-pointing condition ensures that the flow is defined for all forward times; backward trajectories are considered for as long as they remain in the manifold.

Let $p$ be a critical point of $G$, we denote
\[
W^u(p)=\{x:\Phi_t(x)\to p\text{ as }t\to-\infty\},\qquad
 W^s(p)=\{x:\Phi_t(x)\to p\text{ as }t\to+\infty\}.
\]
Their dimensions are $\dim W^u(p)=\operatorname{ind}p$ and $\dim W^s(p)=\dim M-\operatorname{ind}p.$

\begin{definition}
Let $X$ be a negative gradient-like vector field for a Morse
function $G$. We call $X$ \emph{Morse--Smale} if $W^u(p)$ and
$W^s(q)$ intersect transversely for every pair of critical
points $p,q$ of $G$. \footnote{This is the Smale condition for
an adapted pseudo-gradient in \cite[Section~2.2.b]{AudinDamian2014}.}
\end{definition}

For a diffeomorphism $f$, suppose the intersections $f(W^u(p))\cap W^s(q)$ are finite and transverse whenever $p,q$ have the same index.
We define the \emph{geometric intersection matrix} in index $i$ by
\begin{equation}\label{eq:morse-crossing-matrices}
 G_i(f,X)_{qp}=\#\bigl(f(W^u(p))\cap W^s(q)\bigr),
 \qquad \operatorname{ind}p=\operatorname{ind}q=i.
\end{equation}

We say that $f$ \emph{transversely preserves the levels of $X$} if \begin{equation}\label{eq:morse-fitting-avoidance}
 f(W^u(p))\cap W^s(q)=\varnothing,
 \qquad\forall p,q:\operatorname{ind}p<\operatorname{ind}q; \qquad\text{ and}
\end{equation} 
\begin{equation}\label{eq:morse-fitting-transverse}
 f(W^u(p))\pitchfork W^s(q), \quad \#|f(W^u(p))\cap W^s(q)|<\infty
 \qquad \forall p,q:\operatorname{ind}p=\operatorname{ind}q.
\end{equation} For such diffeomorphisms, the following proposition combines Smale's construction of an index-ordered Morse filtration \cite[Theorem~B and Lemma~2.1]{Smale1961} with the fitting theorem of Shub and
Sullivan \cite[Theorem~1.1]{ShubSullivan1975}. 

\begin{proposition}\label{prop:morse-smale-fitting}
Let $M$ be a closed oriented smooth $4$-manifold, let $X$ be a negative gradient-like Morse--Smale field for a Morse function on $M$, and let $f\colon M\to M$ be an orientation-preserving smooth diffeomorphism. 

Suppose that $f$ transversely preserves the levels of $X$. Then $f$ is smoothly isotopic to a fitted Smale diffeomorphism
$f_{\mathrm{fit}}$ satisfying
\begin{equation}\label{eq:morse-fitting-entropy}
 \htop(f_{\mathrm{fit}})
 =\max_i\log\max\{1,\rho(G_i(f,X))\}.
\end{equation}
\end{proposition}

\begin{proof}[Sketch of proof]
Given the Morse--Smale field, Smale's construction gives an indexed handle filtration $N_i$ with inward-pointing boundary for $X$, whose cores and cocores lie in the corresponding unstable and stable manifolds.
Since $f$ transversely preserves the levels of $X$, the forward flow gives
$a,b>0$ such that
\[
 f_0:=\Phi_a\circ f\circ\Phi_b,
 \qquad f_0(N_i)\subset\Int N_i.
\]

For a core $C_p$ and a cocore $K_q$ of the same index, the
intersections $f_0(C_p)\cap K_q$ correspond to
\[
 f(\Phi_b(C_p))\cap\Phi_{-a}(K_q).
\]
The forward flow satisfies $\cup_{b>0}\Phi_b(C_p)=W^u(p)$, and the backward flow satisfies $\cup_{a>0}\Phi_{-a}(K_q)=W^s(q)$. Thus, after increasing $a,b$ if necessary, the intersections between the compact disks are exactly the finitely many intersections in $G_i(f,X)$.
The geometric intersection matrices with respect to this handle decomposition are consequently $G_i(f,X)$. Theorem~\ref{thm:shub-sullivan} therefore gives the fitted Smale diffeomorphism and entropy formula.
\end{proof}

\subsection{An $E_{10}$ plumbing in $X_n$ and the surface diffeomorphism}
\label{subsec:lehmer-fitted}
We first specify a complex structure on $X_n$ by constructing the blowups as follows. This follows \cite[Section~3.2, pp.~37--38]{Shevchishin2010}. 

Let $M$ be a complex manifold and let $A\subset M$ be a subset. The \emph{proper transform} of $A$ after a blowup $\Pi: Bl_pM\to M$ is the set $\tilde A$ defined as the closure of $\Pi^{-1}(A\setminus p)$ in $Bl_pM$.

Starting with $\CP^2$, fix a line $\ell=\{[z_1:z_2:0]\in\CP^2\}$ and a real point $p_1$ on it. First blow up at $p_1$. The proper transform of $\ell$ in this blowup intersects the new exceptional curve at a point $p_2$. Next blow up at $p_2$. The proper transform of $\ell$ intersects the new exceptional curve at a point $p_3$. Blow up at $p_3$. Next, for $4\le i\le10$, we repeatedly take a real point $p_{i}$ on the exceptional curve created by blowing up $p_{i-1}$, disjoint from the proper transform of $\ell$ and all earlier exceptional curves, and blow up at $p_i$.  The resulting complex surface is diffeomorphic to $X_{10}$. For $n>10$, we take the further blowups at $p_{11},\cdots,p_n$ away from the proper transform of $\ell$ and the exceptional curves to get a complex surface diffeomorphic to $X_n$.

Let $S_0$ be the proper transform of $\ell$ and let $S_i$, $1\le i\le9$, be the proper transform of the $i$th exceptional curve. These complex spheres are defined over the reals and have classes  
\begin{equation}\label{eq:lehmer-plumbing-spheres}
 [S_0]=H-E_1-E_2-E_3,\qquad
 [S_i]=E_i-E_{i+1}\quad(1\le i\le9),
\end{equation} where $H,E_1,\ldots,E_n$ form the homology basis used in Section~\ref{subsubsec:coxeter-generators}.

\begin{figure}[htbp]
\centering
\begin{tikzpicture}[x=1.05cm,y=1.05cm]
 \foreach \i in {1,...,9} {\coordinate (s\i) at (\i,0);}
 \coordinate (s0) at (3,1);
 \foreach \i in {0,...,9} {
   \ifodd\i
     \draw[gray,thick,fill=orange!18] (s\i) circle[radius=.525cm];
   \else
     \draw[gray,thick,fill=blue!12] (s\i) circle[radius=.525cm];
   \fi
   \node at (s\i) {$S_{\i}$};
 }
\end{tikzpicture}
\caption{The ten spheres defining $W$. Tangencies in the drawing
represent transverse intersections of spheres.}
\label{fig:lehmer-tree}
\end{figure}
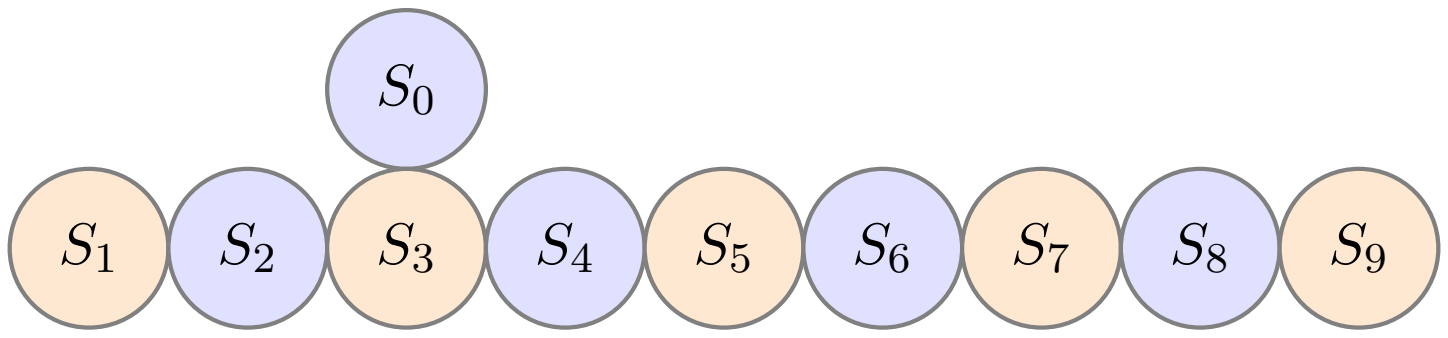

Each $S_i$, $0\le i\le9$, has self-intersection $-2$.
The pairs $(S_i,S_{i+1})$, $1\le i\le8$, and $(S_0,S_3)$ meet transversely at one point, and all other pairs are disjoint, forming the $E_{10}$ configuration in Figure~\ref{fig:lehmer-tree}.

Choose a small conjugation-invariant tubular neighborhood $$W=\nu(S_0\cup\cdots\cup S_9)$$ which is disjoint from the blowups at $p_i,i>10$ if $n>10$. Take
\[
 \iota=\text{complex conjugation}|_W,\qquad
 F=\operatorname{Fix}(\iota).
\]
 
We say that two disk bundles over surfaces are \emph{plumbed}
when product neighborhoods $D^2\times D^2$ are identified by
$(z,w)\mapsto(-w,z)$, exchanging base and fiber coordinates.
To plumb along a tree, take one bundle for each vertex and make one such
identification for each edge, using disjoint neighborhoods.
In our construction, restricting these identifications to the real
coordinates glues the annuli along squares.

\begin{figure}[htbp]
\centering
\includegraphics[width=.9\linewidth]{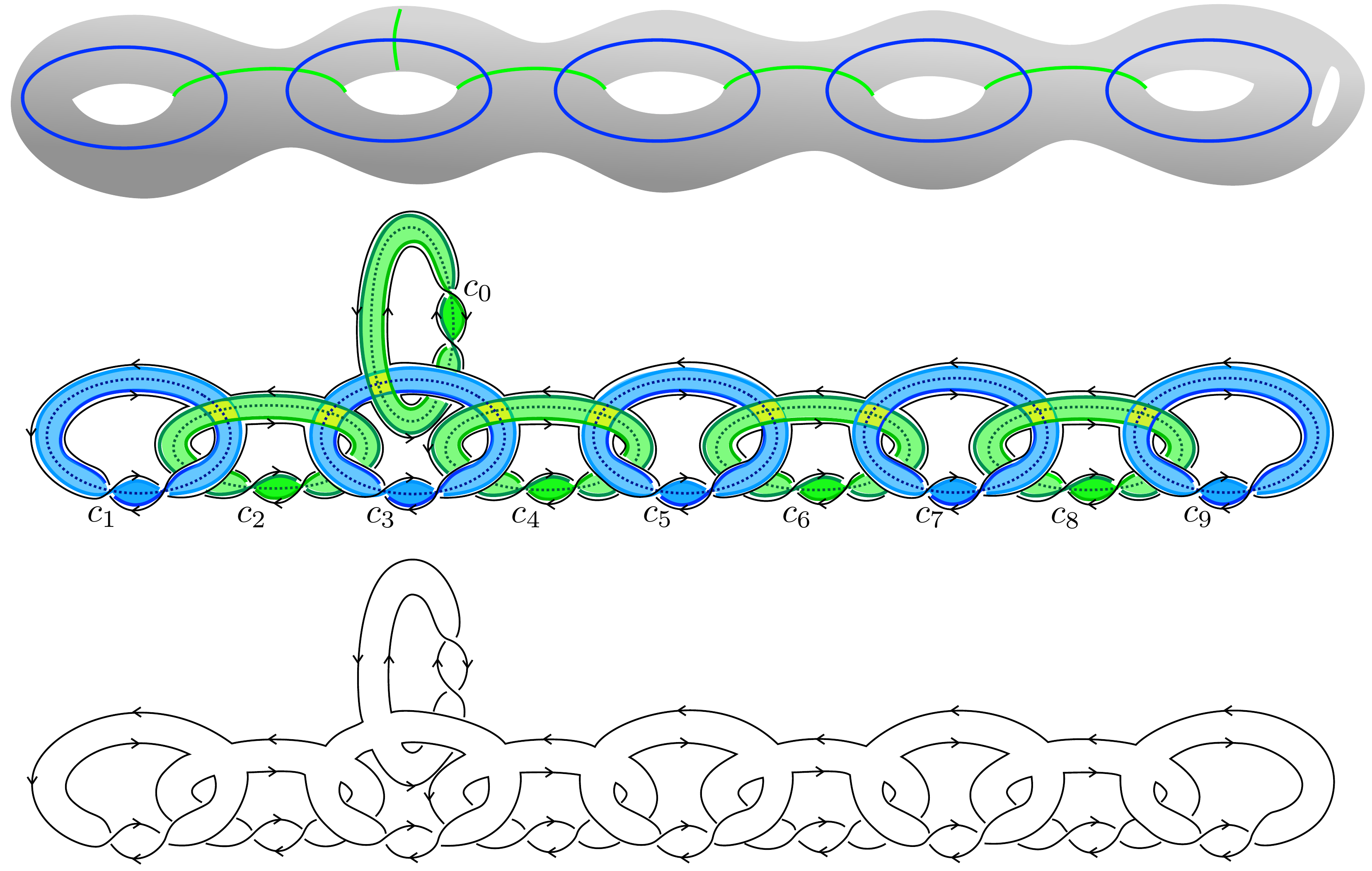}
\caption{The surface $F$ with core curves $c_0,\ldots,c_9$.
The light yellow parallelograms are the plumbing squares.}
\label{fig:surF}
\end{figure}

The neighborhood $W=\nu(S_0\cup\cdots\cup S_9)$ is diffeomorphic to the plumbing of the normal disk bundles of these spheres, each of Euler number $-2$, along their $E_{10}$ intersection tree. The surface $F$ is a properly embedded surface (with boundary) obtained by plumbing ten annuli along the $E_{10}$ tree, as shown in Figure~\ref{fig:surF}. It is a genus-five surface with one boundary component.

Write $c_i=F\cap S_i$, let $\tau_i$ be the positive Dehn twist
supported in a small neighborhood of $c_i$, and let
\begin{equation}\label{eq:lehmer-surface-word}
 h_0=\left(\prod_{i\;\mathrm{even}}\tau_i\right)
     \left(\prod_{i\;\mathrm{odd}}\tau_i\right).
\end{equation}
We fix a compact smooth subsurface $F_0\Subset\Int F$ diffeomorphic to $F$, such that $h_0=id$ on the boundary collar $F\setminus F_0$. 

 The homological entropy of $h_0$ is equal to $\log\lambda_{\mathrm Le}$: its action on $H_1(F;\R)$ is conjugate
to the negative of the $E_{10}$ Coxeter action by \cite[Theorems~8.2 and~8.7]{Leininger2004}.
 
 The next lemma shows that $h_0$ is isotopic to a diffeomorphism whose geometric intersection matrix has spectral radius $\lambda_{\mathrm Le}$ with respect to an appropriate Morse--Smale vector field. 

\begin{lemma}\label{lem:lehmer-surface-entropy}
There exist an orientation-preserving smooth diffeomorphism
$h\colon F\to F$, isotopic to $h_0$ relative to the boundary
collar $F\setminus F_0$, a Morse function $G_F$, and a smooth Riemannian metric on $F$ such that $X_F=-\nabla G_F$ is Morse--Smale, with the following properties.
\begin{enumerate}
\item The action on homology realizes Lehmer's number: $\det(tI-h_{*}|_{H_1})=L(-t).$
\item For some integer $m\ge1$, the field $X_F$ has $m$ minima, $m+9$ saddles, and no maxima, and the collar has the description $F\setminus F_0=\{p:C_1<G_F(p)\le C_2\}$.
\item The diffeomorphism $h$ transversely preserves the levels of $X_F$ and the geometric intersection matrices satisfy
\begin{equation}\label{eq:lehmer-surface-count}
 \rho(G_0( h,X_F))=1,\qquad
 \rho(G_1( h,X_F))=\lambda_{\mathrm Le}.
\end{equation}
\item For any critical point $p$ that is a saddle, the unstable manifold $W^u(p)$ is disjoint from $F\setminus F_0$.
\end{enumerate}
\end{lemma}

The homological computation and the construction of the required Morse--Smale field, using the surface train-track construction of Bestvina--Handel, are given in Appendix~\ref{app:lehmer-surface-count}.

The main goal of the rest of this section is to show that the map $h$ and the field $X_F$ can be extended to a diffeomorphism $g$ and a field $X$ on $X_{n}$ for which the internal geometric intersection matrices in $W$ correspond to those of the surface, with the index increased by one.

\begin{proposition}\label{prop:lehmer-supported-realization}
For every $n\ge10$, there exist a smooth diffeomorphism $g\colon X_n\to X_n$ and a negative gradient-like Morse--Smale field $X$ on $X_n$ such that the following properties hold:
\begin{enumerate}
\item The field $X$ points strictly inward on $\partial W$. For some integer $m\ge1$, it has exactly two minima, $m$ index $1$ points, and $m+9$ index $2$ points in $W$, and $n-9$ index $2$ points and one maximum outside $W$.
\item The diffeomorphism $g$ transversely preserves the levels of $X$, and its geometric intersection matrices satisfy
\[
 \rho(G_2(g,X))=\lambda_{\mathrm Le},\qquad
 \rho(G_i(g,X))=1\quad(i=0,1,4).
\]
\item The homology action of $g$ satisfies
\begin{equation}\label{eq:lehmer-global-homology}
 \det(tI-g_{*2})=(t-1)^{n-9}L(t).
\end{equation}
\end{enumerate}
\end{proposition}

We shall construct the isotopy class of $g$ in Subsection~\ref{subsec:lehmer-quotient}, construct the field $X$ in $W$ in Subsection~\ref{subsec:lehmer-handles}, and extend the field and prove the proposition in Subsection~\ref{subsec:lehmer-completion}. In Appendix~\ref{subsec:mcmullen-isotopy}, we show that $g$ is in the same isotopy class as McMullen's construction.

Theorem~\ref{thm:lehmer-fitted-intro} then follows directly from Propositions 
\ref{prop:morse-smale-fitting} and \ref{prop:lehmer-supported-realization}. 

\begin{proof}[Proof of Theorem~\ref{thm:lehmer-fitted-intro}]
Apply Proposition~\ref{prop:morse-smale-fitting} to the pair
$(g,X)$ on $X_n$ in Proposition~\ref{prop:lehmer-supported-realization}.
It gives a fitted Smale diffeomorphism $f_n$ smoothly isotopic
to $g$, with
\[
 \htop(f_n)=\max_i\log\max\{1,\rho(G_i(g,X))\}
 =\log\lambda_{\mathrm Le}=\hhom(f_n).
\]
The lower bound in Proposition~\ref{prop:homological-minima} gives
$\mu_H(X_n)=\eta_H(X_n)=\log\lambda_{\mathrm Le}$. For $n=10$, the
separate comparison in Theorem~\ref{thm:lehmer-mcmullen-isotopy} identifies the smooth isotopy class with McMullen's automorphism.
\end{proof}
\subsection{The quotient ball and the lifted page return}
\label{subsec:lehmer-quotient}
We first construct an extension of $h$ to a diffeomorphism $\hat g$ of $W$.

\subsubsection{The open book construction}
\begin{figure}
    \centering
    \includegraphics[width=0.9\linewidth]{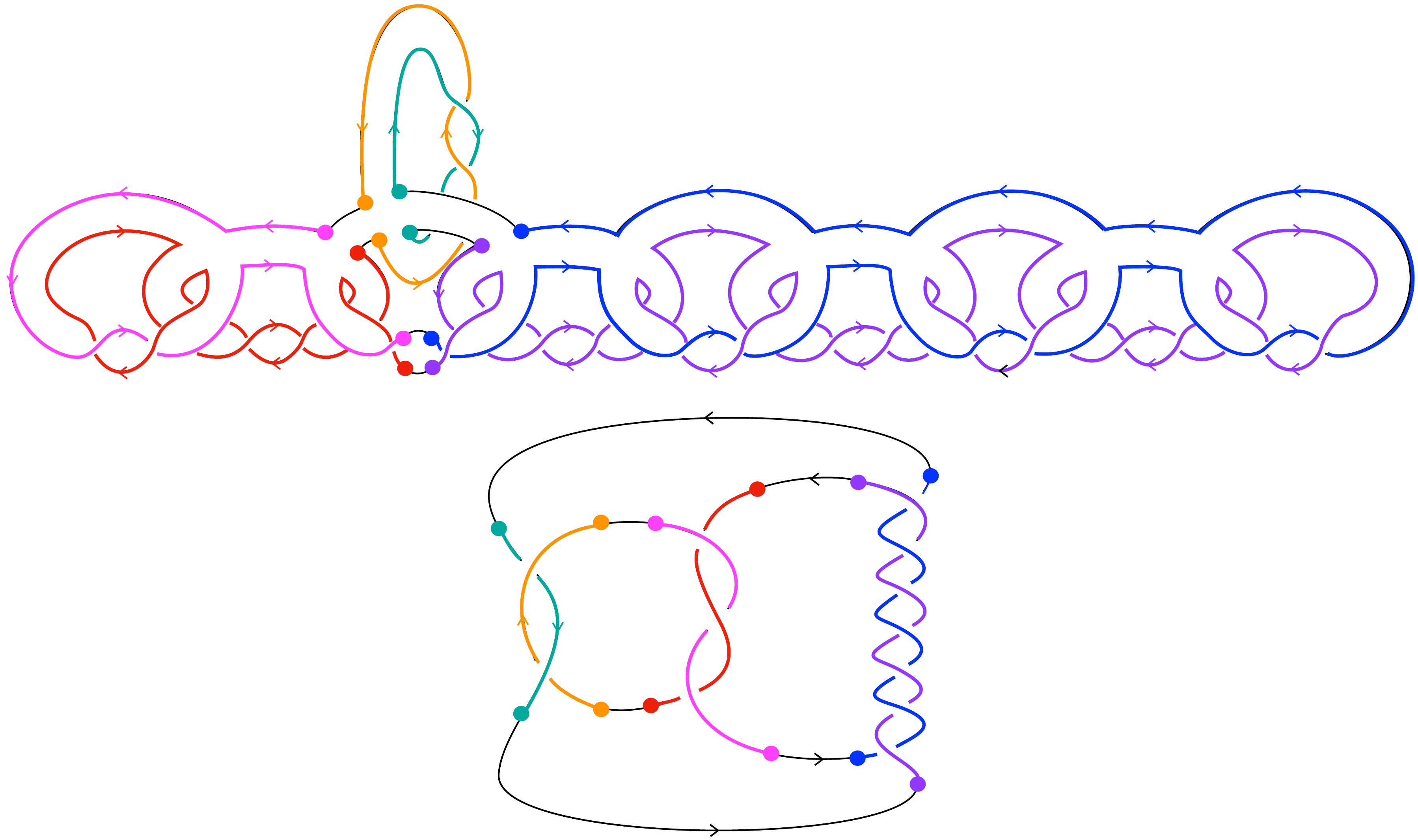}
    \caption{The boundary of $F$ is a $(-2,3,7)$ pretzel knot.}
    \label{fig:prez}
\end{figure}

Let $K=\partial F= P(-2,3,7)\subset S^3$ be the $(-2,3,7)$ pretzel knot (see Figure~\ref{fig:prez}). By \cite[Section~6, Example~3]{Hironaka2004Coxeter}, the complement $S^3\setminus K$ fibers over $S^1$ with fiber diffeomorphic to $\Int F$. Moreover, the monodromy on the fiber is isotopic to $h_0$; see \cite[Section~8.4, Theorem~8.7]{Leininger2004}.

This gives an open book on $S^3$, with binding $K$ and the fibers as pages. Since $h_0= h=\id$ near the boundary, the open book can also be viewed as
\[
S^3=M_{h}\mathop{\cup}_{\partial F_0\times S^1}         (\partial F_0\times D^2), 
\qquad  M_{h}:=(F_0\times\R)/\bigl((x,t+1)\sim( h(x),t)\bigr),
\qquad K=\partial F_0\times\{0\}.
\] 
``Flipping the pages'' gives a smooth flow $\Psi_s\in \mathrm{Diff}(S^3), s\in [0,1]$ given by
\begin{equation}\label{eq:lehmer-page-flow}
 \Psi_s[x,t]=[x,t+s],\quad[x,t]\in M_{h};\qquad
 \Psi_s(k,z)=(k,e^{2\pi is}z), \quad (k,z)\in \partial F_0\times D^2.
\end{equation}
In particular, $\Psi_1$ restricts to $h$ on each page and is 
the identity in $\partial F_0\times D^2$ around the binding. The binding $K$ is invariant under the whole flow.

\subsubsection{The branch surface as a pushed-in page}
Let $\iota$ be complex conjugation as in
Section~\ref{subsec:lehmer-fitted}. Then the quotient $W/\iota$ is diffeomorphic to $B^4$ and the projection
\begin{equation}\label{eq:lehmer-quotient}
 \pi:W\longrightarrow W/\iota\cong B^4,
\end{equation}
is a branched cover, branching over $\pi(F)\simeq F$; see, e.g., \cite[Section~2, especially p.~118]{AkbulutKirby1980} or \cite[Section~6.1, Lemma~6.5 and Figure~5]{EtnyreGolla2022}. We identify $W/\iota$ with $B^4$ and $\pi(F)$ with $F$. 

\begin{figure}
    \centering
    \includegraphics[width=0.5\linewidth]{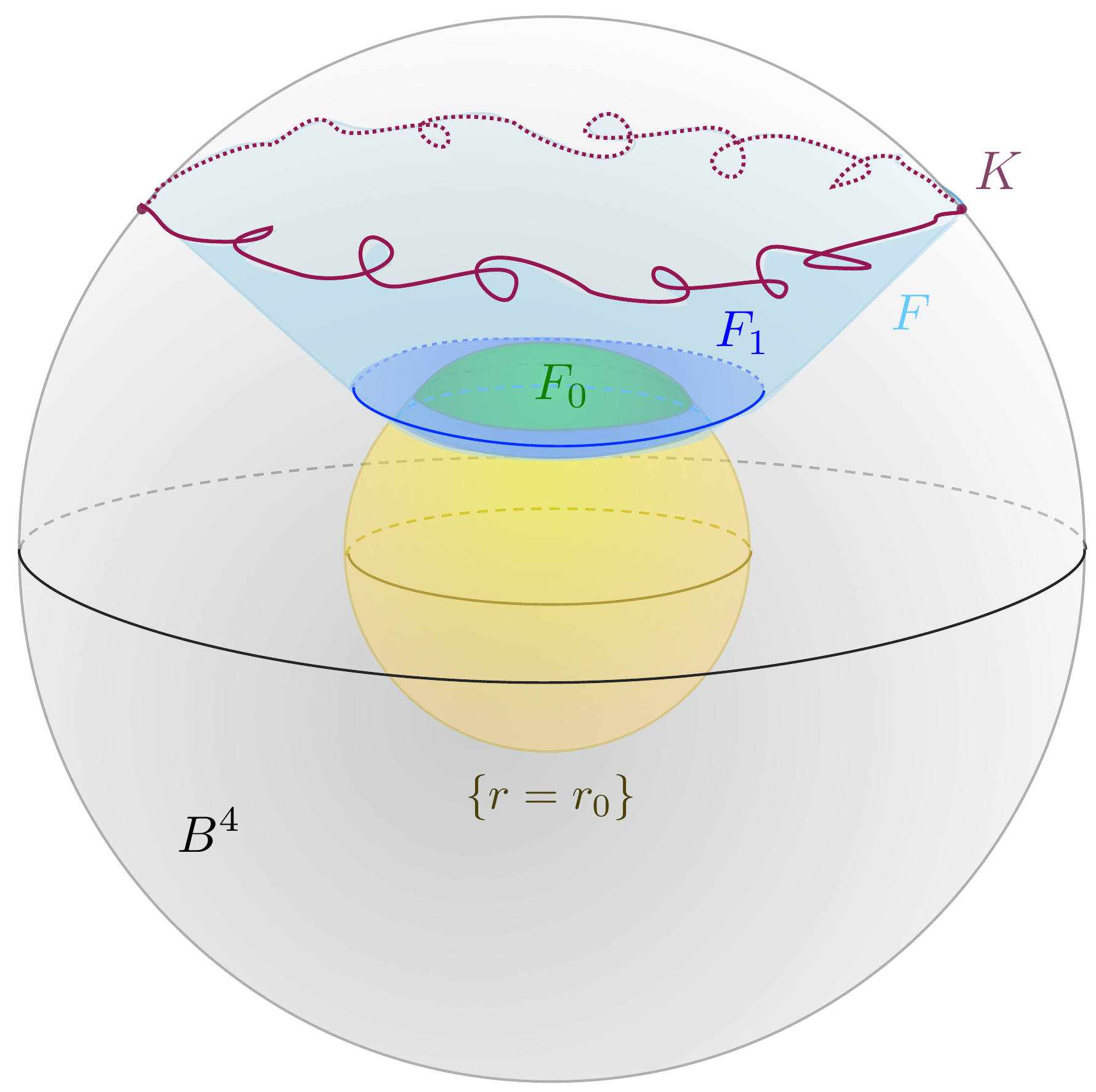}
    \caption{$F\subset B^4$ in the radial coordinates, with the $r_0$-level depicted by the yellow sphere; $F_0$ the green cap, $F$ the blue surface, $F_1$ the dark blue corner turning part, $K$ the purple boundary.}
    \label{fig:Fplacement}
\end{figure}

We have $F\cap\partial B^4=K$. We choose smooth radial coordinates $(r,y)\in(0,1]\times S^3$ on $B^4\setminus\{o\}$, with a chosen center $o=\{r=0\}$, such that $r(p)=d(p,o)^2$ near $o$, and $dr\neq0$ except at $o$. Fix $r_0=1/2$. We arrange $r$ so that
\begin{equation}\label{eq:lehmer-radial-page}
 F=(\{r_0\}\times F_0\bigr)
       \cup F_1 \cup \bigl([r_0+\epsilon,1]\times K\bigr),
\end{equation} where $F_0\subset F$ is identified with part of a page $F_0\times \{0\}\subset M_h\subset S^3=\{r=r_0\}$ in the open book construction, and $F_1$ is a small collar in $F$ outside $F_0$ which rounds the corner in the
neighborhood $(r_0,r_0+\epsilon)\times (\partial F_0\times D^2)$ where $0<\epsilon<0.1$. See Figure~\ref{fig:Fplacement}.

We explicitly write down $F_1$ as follows. Use coordinates $(k,z)\in \partial F_0\times D^2\subset S^3$ and $(r,k,z)\in (r_0,r_0+\epsilon)\times (\partial F_0\times D^2)\subset B^4$.
We take
\[
 F_1=\{(r,k,\beta(r)):r_0\le r\le r_0+\epsilon\},
\]
where $\beta:[r_0,r_0+\epsilon]\to[0,1]\subset D^2$
is continuous, smooth away from $r_0$, and satisfies
\[
 \beta(r_0)=1,\qquad \beta(r_0+\epsilon)=0,\qquad
 \beta'(r)<0\quad\forall r_0<r<r_0+\epsilon;
\]
with higher derivatives
\[
 (\beta^{-1})^{(j)}(1)=0,\qquad
 \beta^{(j)}(r_0+\epsilon)=0
 \quad\text{for every }j\ge1.
\]
This ensures that $F_1$ joins smoothly to the flat part $\{r_0\}\times F_0$
and the radial binding part $[r_0+\epsilon,1]\times K$.

\subsubsection{Extending $h$ by flipping pages}
We now extend $h$, which acts on $F_0\Subset F\subset B^4$, to the $4$-manifold $W$ by flipping the pages on different radial levels of $B^4$ and lifting to $W$.

Choose a smooth function $\chi:[0,1]\to[0,1]$ such that
\[
 \chi(r)=0,\quad r \in (0,2\epsilon)\cup (1-2\epsilon,1);
 \qquad
 \chi(r)=1,\quad r\in(r_0-2\epsilon, r_0+2\epsilon).
\]
Define a diffeomorphism $\bar g:B^4\to B^4$ by
\begin{equation}\label{eq:lehmer-ball-return}
 \bar g(o)=o,\qquad \bar g(r,y)=(r,\Psi_{\chi(r)}(y)),
\end{equation} where $\Psi_s$ is the page-flipping flow in Equation~\ref{eq:lehmer-page-flow}.
By construction, $\bar g$ is a smooth diffeomorphism equal to the identity near the center and the boundary, with \[r\circ \bar g=r,\quad  \bar g(F)=F,\quad \bar g|_{F}=h.\]

We lift $\bar g$ to a diffeomorphism $\hat g$ of $W$. In a tubular neighborhood of $F_0$ in $W$, the lift is locally a product of the form $h\times \iota$. In the neighborhood of $F-F_0\approx [r_0,1]\times K\times D^2$, the rotation by $2\pi \chi(r)$ in $D^2$ in $B^4$ lifts to the rotation by $\pi\chi(r)$ in the $D^2$-coordinate in $W$. Note that $\chi(r)=1, \; r\in (r_0-2\epsilon,r_0+2\epsilon)$, so the corner rounding does not affect the lifting. Outside the neighborhood of $F$, the lift extends with $\hat g=\id$ near the boundary $\partial W$ and $\hat g=\iota$ near $\pi^{-1}(o)$. 

By construction, $\hat g$ is equal to the identity near $\partial W$, so we may extend it by the identity to the ambient manifold $X_n$. By a slight abuse of notation, we also denote the extended map by $\hat g$.

Let $R=r\circ \pi$ be the lift of $r$. Then $\hat g$ satisfies \[
 R\circ\hat g=R,\qquad
 \hat g(F)=F,\qquad \hat g|_F=h.
\]

\subsection{The vector field on $W$}
\label{subsec:lehmer-handles}

 In this section, we extend $X_F$ on $F$ to a Morse--Smale vector field on $W$ and compute the geometric intersection matrix $G_i(g,X)$ inside $W$.

\subsubsection{Extending $X_F$ to $W$}
Let $R=r\circ\pi$. Take $G_F$ from Lemma~\ref{lem:lehmer-surface-entropy}, so that $X_F=-\nabla G_F$. 

We shall take a small open neighborhood $B_{F_0}$ of $F_0$ and a vector field of the form $$X=-\nabla R-\kappa \nabla \tilde G_F,$$ where $\kappa=0$ outside $B_{F_0}$, and $\tilde G_F$ is an extension of $G_F$ to $B_{F_0}$.

Choose a compact subsurface $F_2\Subset\Int F$, obtained by extending $F_0\cup F_1$ a little into the radial collar, such that $F_0\cup F_1\Subset\Int F_2$. Take an $\iota$-equivariant product tubular neighborhood in $W$,
\[
 B_{F_0}\cong\Int F_2\times D^2_\eta,
\]
where $D^2_\eta$ is the open disk of radius $\eta$ with coordinates $(a,b)\in D^2$, such that locally in a small neighborhood of $F_0$, $R$ has the form $R(p,a,b)=R|_F(p)+a^2-b^2$.  Define
\[
 \widetilde G_F(p,a,b)=G_F(p).
\]

\begin{figure}
    \centering
\includegraphics[width=0.8\linewidth]{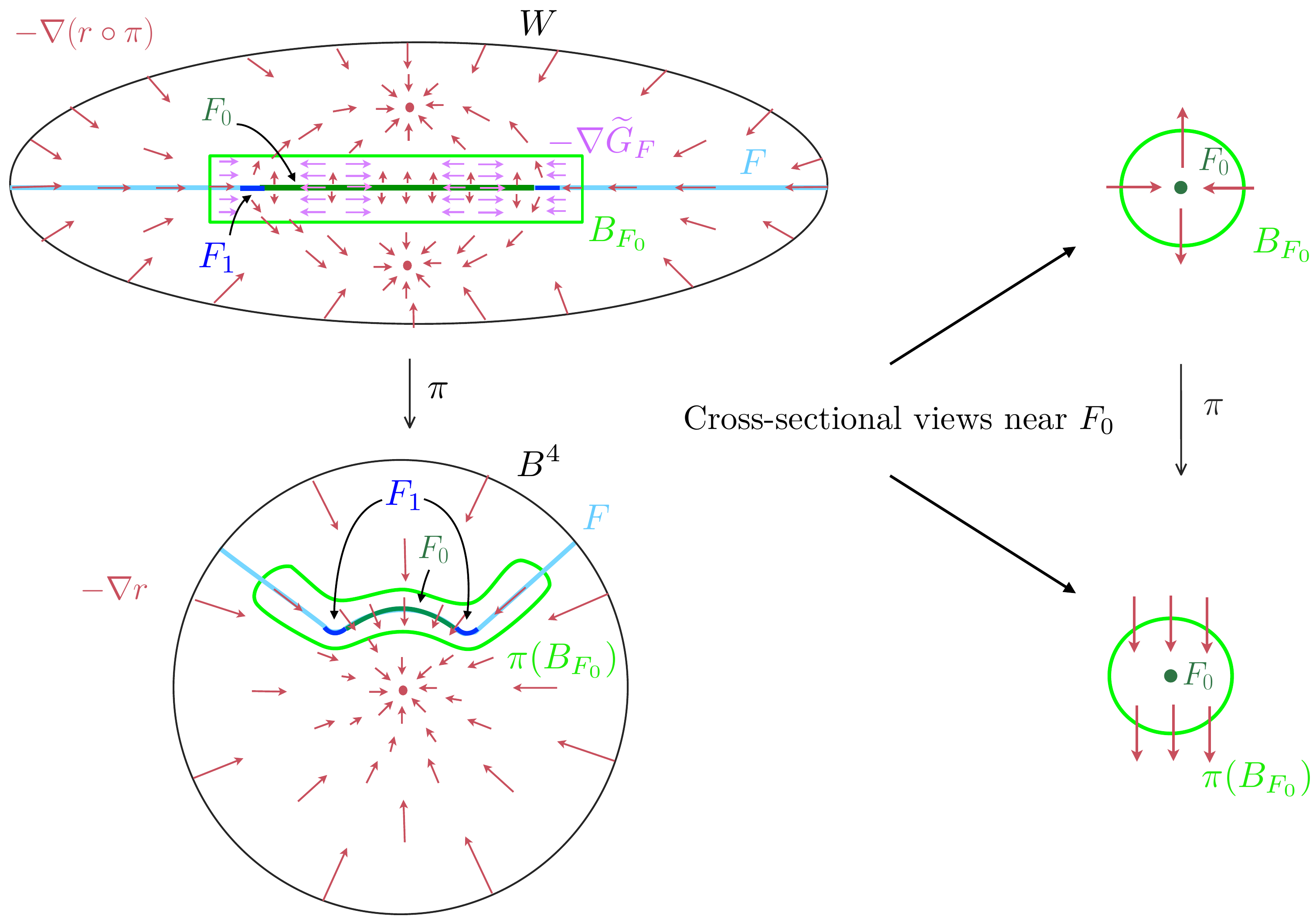}
    \caption{The left hand side shows $B_{F_0}$ in green, $-\nabla (r\circ \pi)$ in red, and $-\nabla\tilde G_F$ in pink; the right hand side shows $-\nabla (r\circ \pi)$ in a cross section normal to $F_0$ near $F_0$. }
    \label{fig:vecfields}
\end{figure}

See Figure~\ref{fig:vecfields} for an illustration of $B_{F_0}$ and the vector fields $-\nabla R=-\nabla (r\circ \pi)$ and $-\nabla\tilde G_F$. 

On $B_{F_0}$ use the product metric $g_F+(da^2+db^2)$, and extend it smoothly to $W$. Let $\kappa:W\to[0,1]$ be a smooth function such that
\[
 \kappa=1\text{ near }F_0\cup F_1,\qquad
 \operatorname{supp}\kappa\Subset B_{F_0}.
\]
We now take $X=-\nabla R-\kappa\nabla\widetilde G_F$, which is well-defined since $\widetilde G_F$ is defined on the support of $\kappa$.

\subsubsection{$X$ is Morse--Smale}

By our construction, near $\partial W$, the vector field $X=-\nabla R$ points inward.

In the product metric, $\nabla\widetilde G_F=(\nabla_FG_F,0,0)$. By the formula for $R$ in the local coordinates, we have $\nabla R=\nabla_FR|_F+2a\partial_a-2b\partial_b$ near $F_0$.

Since $R|_F$ strictly increases as we move outward in the collar $F_2\setminus F_0$ in the direction of $\nabla_FG_F$, we have $\nabla_FG_F(R)>0$ on $F_2\setminus F_0$. Combining this with the formulas above, we see that $\langle\nabla R,\nabla\widetilde G_F\rangle\ge0$ in a neighborhood of $F_0$ and $\langle\nabla R,\nabla\widetilde G_F\rangle>0$ on $F_2\setminus F_0$. Therefore, by continuity, for a sufficiently small $\eta$, we have
\begin{equation}\label{eq:lehmer-mixed-gradient}
 \langle\nabla R,\nabla\widetilde G_F\rangle\ge0
 \qquad\text{on }B_{F_0}.
\end{equation}

Take
$
 G=R+\delta\kappa\widetilde G_F$,
where $\delta>0$ will be chosen later. Then differentiation gives
\begin{align*}
 X(G)={}&-|\nabla R|^2
 -(1+\delta)\kappa\langle\nabla R,\nabla\widetilde G_F\rangle
 -\delta\kappa^2|\nabla\widetilde G_F|^2
 +\delta\widetilde G_FX(\kappa).
\end{align*}
The first three terms are nonpositive by \eqref{eq:lehmer-mixed-gradient}. 
The critical set of $R$ is $F_0\cup\pi^{-1}(o)$: on $F\setminus F_0$ we have $d(R|_F)\neq0$, and away from $F$ the covering is a local diffeomorphism.  Since $\kappa$ is constant near the critical set of $R$, $|\nabla R|^2$ is bounded away from zero on the compact set $\operatorname{supp}d\kappa$. We can thus choose $\delta>0$ so that $\delta|\widetilde G_FX(\kappa)|<|\nabla R|^2$ on this set. Elsewhere the last term vanishes, so $X(G)<0$ outside $F_0\cup\pi^{-1}(o)$.

Inside $F_0$, we have $X(G)=-\delta |\nabla \tilde G_F|^2<0$ except at the critical points of $G_F$. By Lemma~\ref{lem:lehmer-surface-entropy}, there are $m$ minima in $F_0$ and $m+9$ saddles in $F_0$. These critical points become index $1$ and index $2$ critical points of $X$, since $X=X_F-2a\partial_a+2b\partial_b$ in a small neighborhood of $F_0$, with $X|_{F_0}=X_F$.

This shows that $X$ is a gradient-like vector field, with $2$ index-$0$, $m$ index $1$ and $m+9$ index-$2$ critical points in $W$ as described above.

Finally, all critical points of $X$ of index $1$ or $2$ lie in $F_0$, where $R=r_0$. The function $R$ is nonincreasing along trajectories:
\[
 X(R)=-|\nabla R|^2-\kappa\langle\nabla R,\nabla\widetilde G_F\rangle\le0.
\]
If a trajectory joins two such critical points, $R$ has the same limiting value at both ends and must be constant. The formula then gives $\nabla R=0$ along the trajectory, so it lies in $F_0$. Apart from these trajectories, $R$ increases along stable manifolds in backward time and decreases along unstable manifolds in forward time. At a point $x\in W^u(p)\cap W^s(q)\subset F_0$, the local product coordinates give
\[
 T_xW^u(p)=T_x(W^u(p)\cap F)\oplus\mathbb R\partial_b,
 \qquad
 T_xW^s(q)=T_x(W^s(q)\cap F)\oplus\mathbb R\partial_a.
\]
Therefore, all stable and unstable intersections are transverse and $X$ is Morse--Smale.

\subsubsection{The intersection matrix}
By our description of the critical points of $X$, the two minima in $\pi^{-1}(o)$ are exchanged by $\widehat g$.

For any index-$1$ or $2$ saddle $p$ of $X$, we have
\[
 W^s(p)\setminus F_0\subset\{R>r_0\},\qquad
W^u(p)\setminus F_0\subset\{R<r_0\}.
\]
Therefore, since $\hat g$ preserves $R$ and $F_0$, the intersections between images of unstable manifolds and stable manifolds are all inside $F_0$. On the other hand, we have $\hat g|_{F_0}=h$ and $X|_{F_0}=X_F$. 

Since $h$ preserves the levels of $X_F$, this shows that $\hat g$ also preserves the levels of $X$.
The geometric intersection matrices are \begin{equation} \label{eq:lehmer-internal-matrices} G_0(\widehat g|_W,X)=\begin{pmatrix}0&1\\1&0\end{pmatrix},\qquad G_1(\hat g|_W,X)=G_0( h,X_F),\qquad G_2(\hat g|_W,X)=G_1(h, X_F).\end{equation}

\subsection{The global vector field and its homology action}
\label{subsec:lehmer-completion}
We now extend $X$ to a global Morse--Smale vector field on $X_n$ and complete the proof of Proposition~\ref{prop:lehmer-supported-realization}.
\subsubsection{Handle decomposition relative to $W$}
We first show that $X_n$ admits a decomposition
\begin{equation}\label{eq:lehmer-explicit-completion}
 X_n=W\cup\bigcup_{a=1}^{n-9}H^{2,\mathrm{ext}}_a\cup H^4.
\end{equation}
For $n=10$, let $E_{10}$ also denote the last exceptional sphere in the chosen blowup configuration. It intersects $S_9$ once and is disjoint from $S_0,\ldots,S_8$. Choose $W$ so that $E_{10}\cap W$ is a small disk around this intersection. The closure of $E_{10}\setminus W$ is a disk, and its tubular neighborhood is a $2$-handle $H^{2,ext}_1$ attached to $\partial W$ with framing $-1$. 

The divisor $ S_0\cup\cdots\cup S_9\cup E_{10}$  is the full inverse image of the original line $\ell$ under the ten blowups of $X_{10}$. The complement of a tubular neighborhood of $\ell$ in $\CP^2$ is the standard $4$-ball. Therefore the complement of $W\cup H^{2,ext}_1$ remains the same standard $4$-ball. This proves \eqref{eq:lehmer-explicit-completion} for $n=10$.

For $n>10$, choose the additional $n-10$ blowup centers in the interior of the neighborhood of $ S_0\cup\cdots\cup S_9\cup E_{10}$, outside $W$ and the divisor. These give $n-10$ further $2$-handles attached disjointly along $(-1)$-framed unknots. Again, the complement of these handles is the same as the complement of a tubular neighborhood of $\ell$ in $\CP^2$ after blowing down all the exceptional curves, which is a $4$-ball. Hence there are $n-9$ relative $2$-handles and one $4$-handle.

\subsubsection{Extending the vector field}
Consider the decomposition
$$
 X_n=W\cup\bigcup_{a=1}^{n-9}H^{2,\mathrm{ext}}_a\cup H^4.$$

For each critical point $p\in F_0$, the intersection $W^s(p)\cap\partial W$ is a circle if $p$ has index $2$ and a surface if $p$ has index $1$. Since $\partial W$ is $3$-dimensional, we can isotope the attaching link to be disjoint from these circles and transverse to these surfaces.

Since $X$ points inward along $\partial W$, we can extend it across the remaining handles in \eqref{eq:lehmer-explicit-completion} to a gradient-like vector field on $X_n$ \cite[Theorems~3.12--3.13 and the remark on simultaneous attachments on p.~35]{Milnor1965}. On each index $i$ handle with coordinates $(u,v)\in D^i\times D^{4-i}$, we use the negative gradient of $-|u|^2+|v|^2$; near the attaching regions, we adjust the fields so that they agree.

This gives a gradient-like vector field $X$ on $X_n$ with $n-9$ index-$2$ critical points and one index-$4$ critical point outside $W$, located at the centers of the added handles. Moreover, for each index-$2$ critical point $p$, the stable manifold $W^s(p)$ is the cocore when restricted to the handle, and the unstable manifold $W^u(p)$ is the core outside $W$.

Therefore, the transversality between stable manifolds of critical points $q\in F_0$ and the attaching circles in $\partial W$ shows that $W^u(p)\cap W^s(q)=\varnothing $ if $p\notin W, q\in W$ are index-$2$ critical points, and $W^u(p)\cap W^s(q)$ is transverse if $p\notin W$ has index $2$ and $q\in W$ has index $1$. Moreover, by our construction $W^s(p)$ is disjoint from $W$ for any critical point $p\notin W$. This shows that the extended field is Morse--Smale. 

\subsubsection{The intersection matrix}
The map $\hat g$ preserves the levels of $X$ on $X_n$: it already preserves them in $W$ and is the identity on $X_n\setminus\Int W$.

We now isotope $\hat g$ inside $W$ so that all intersections between stable manifolds and images of unstable manifolds of points of the same index are transverse. 

We note that the only possible non-transverse intersections are $$K_1=\{x\in\hat{g}(W^u(p))\cap W^s(q): p\notin W,q\in W, \mathrm{ind} ( p)=\mathrm{ind} ( q)=2\}.$$ The set $K_1$ lies in $\Int W$ since $\hat g=\id$ near $\partial W$ and we already arranged the attaching circles to be disjoint from the stable disks on $\partial W$.

The intersections given by index $2$ critical points in $W$ are
\[
 K_2=\{x\in\hat g(W^u(q_1))\cap W^s(q_2):
 q_1,q_2\in W,\ \operatorname{ind}q_1=\operatorname{ind}q_2=2\},
\]
a finite subset of $F_0$.

For a Morse--Smale vector field, the closure of an unstable manifold is in the union of itself with all lower-index unstable manifolds. Therefore, $\overline{W^u(p)}\cap \mathrm{int}(W^u(q))=\varnothing$ for any $p\neq q$ of the same index. Since $\hat g^{-1}(K_2)\subset   \bigcup_{\substack{q\in W\\\operatorname{ind}q=2}}\mathrm{int}(W^u(q))$, $K_2$ is disjoint from the compact set
 $
 \bigcup_{\substack{p\notin W\\\operatorname{ind}p=2}}
       \hat g\bigl(\overline{W^u(p)}\bigr).$
Consequently we have $d(K_1,K_2)>0.$ 

We also see that $K_1$ is compact. Note that the closure of $W^s(q)$ is disjoint from $\bigcup_{\substack{q\in W\\\operatorname{ind}q<2}} \hat g(W^u(q))$ since $\hat g$ preserves the levels. Therefore, any limit point of $K_1$ is still in $K_1$ and $$d\big(K_1, \bigcup_{\substack{q\in W\\\operatorname{ind}q<2}} \hat g(W^u(q))\big)>0.$$

We can therefore apply a small ambient isotopy supported near $K_1$ in $\Int W$, disjoint from the lower levels $\bigcup_{\substack{q\in W\\\operatorname{ind}q<2}} \hat g(W^u(q))$ and $K_2$, to make the intersections in $K_1$ transverse. Compactness ensures that the transverse intersections are finite. This shows that the resulting diffeomorphism $g$ transversely preserves the levels of $X$.

Listing the critical points in $W$ first, we have therefore obtained the complete intersection matrices
\begin{equation}\label{eq:lehmer-global-blocks}
\begin{aligned}
 G_0(g,X)&=\begin{pmatrix}0&1\\1&0\end{pmatrix},
 &G_1(g,X)&=G_0(h,X_F),\\
 G_2(g,X)&=\begin{pmatrix}G_1(h,X_F)&*\\0&I_{n-9}\end{pmatrix},
 &G_4(g,X)&=[1].
\end{aligned}
\end{equation}
There are no index $3$ critical points. 

\subsubsection{The homology action}
We compute the homology action of $g$ using the Morse complexes of $X_F$ on $F$ and $X$ on $W$. Orient the unstable manifolds of
$X_F$, and write
\[
 \partial_F\colon C_1(F)\longrightarrow C_0(F)
\]
for the Morse differential, which counts oriented trajectories from saddles to minima with $C_1(F)\cong\Z^{m+9}$ and $C_0(F)\cong\Z^{m}$.

Each critical point of $X_F$ gives a critical point of $X$ with index increased by one. The remaining critical points in $W$ are the two minima $\pi^{-1}(o)=\{o_-,o_+\}$.

Thus
\[
 C_2(W)=C_1(F),\qquad C_1(W)=C_0(F),\qquad
 C_0(W)\simeq  \Z\langle o_-,o_+\rangle.
\]
Orient each index-one unstable manifold in $W$ from $o_-$ to $o_+$. Orient each index-two unstable manifold in $W$ by its surface unstable direction followed by the additional normal unstable direction.

Every trajectory joining an index-two point to an index-one point in $W$ lies in $F_0$ and agrees with the corresponding trajectory of $X_F$, with the same sign.
Moreover, the two descending branches of each index-one unstable manifold end at $o_-$ and $o_+$, respectively.
Consequently the Morse complex of $W$ is
\[
 0\longrightarrow C_1(F)
 \xrightarrow{\partial_F}C_0(F)
 \xrightarrow{\partial_1}
 \Z\langle o_-,o_+\rangle\longrightarrow0.
\]
Here $\partial_1(p)=o_+-o_-$ for each minimum $p$ of $G_F$.
 Hence we have 
\begin{equation}\label{eq:lehmer-suspension-isomorphism}
 H_2(W;\Z)=\ker\partial_F\cong H_1(F;\Z); \qquad H_1(W;\Z)=0.
\end{equation}

Let $A_i(h)$ denote the matrices of the Morse chain map induced
by $h$, with source critical points indexing columns. Represent
$\partial_F$ in the same convention. The chain-map identity is
\[
 \partial_F A_1(h)=A_0(h)\partial_F.
\]
We use $A_i(\hat g|_W)$ for the corresponding matrices
on the Morse complex of $W$.

Near $F_0$, $\hat g$ is the product $h\times\iota$, which reverses the additional normal unstable direction.
Therefore, our analysis of the intersections gives
\[
 A_0(\hat g|_W)=\begin{pmatrix}0&1\\1&0\end{pmatrix},
 \qquad A_1(\hat g|_W)=-A_0(h),\qquad A_2(\hat g|_W)=-A_1(h).
\]
Restricting the degree-two map to $\ker\partial_F$ gives
$
 \hat g_*|_{H_2(W;\Z)}
 \cong-h_*|_{H_1(F;\Z)}.$
 
By Lemma~\ref{lem:lehmer-surface-entropy}, we have $\det(tI-h_*|_{H_1(F;\Z)})=L(-t)$, and so
$\det(tI-\hat g_*|_{H_2(W)})=L(t)$.

Finally, $W$ is forward invariant under $X$, so its Morse complex is a subcomplex of the Morse complex of $X_n$ whose quotient complex has $n-9$ generators in degree two and
one in degree four. Together with
$H_1(W;\Z)=0$, its homology exact sequence gives
\[
 0\longrightarrow H_2(W;\Z)
 \longrightarrow H_2(X_n;\Z)
 \longrightarrow H_2(X_n,W;\Z)
 \longrightarrow0,
 \qquad
 H_2(X_n,W;\Z)\cong\Z^{n-9}.
\]
The map $\widehat g$ is the identity outside $W$ and near
its boundary, so its action on this relative group is the
identity. Consequently
\[
 \det(tI-\widehat g_{*2})=(t-1)^{n-9}L(t).
\]
Since $g$ is isotopic to $\widehat g$, this proves \eqref{eq:lehmer-global-homology}.

\begin{proof}[Proof of
Proposition~\ref{prop:lehmer-supported-realization}]
We have so far constructed the Morse--Smale field $X$ that has the properties of item (1), and the diffeomorphism $g$ that preserves the levels and has geometric intersection matrices as in Equation~\ref{eq:lehmer-global-blocks}. Therefore, we have $\rho(G_i(g,X))=1, \quad i=0,1,4$ and $\rho(G_2(g,X))=\max\{\rho(G_1(h,X_F)),1\}=\lambda_{\mathrm Le}$ by Lemma~\ref{lem:lehmer-surface-entropy}, which proves item (2).

The calculation of the characteristic polynomial proves item (3), completing the proof.
\end{proof}

\appendix
\setcounter{section}{0}

\section{The surface handle decomposition and its intersection matrix}
\label{app:lehmer-completion}
\label{app:lehmer-surface-count}

We prove Lemma~\ref{lem:lehmer-surface-entropy} in this appendix. We first compute the homological action of $h_0$. Then, we use the Bestvina--Handel algorithm for the surface map to construct a handle decomposition of $F$ (and the corresponding Morse-Smale vector field) with the desired growth of geometric intersection matrices.

The realization of Lehmer's number by pseudo-Anosov mapping class is due to Leininger~\cite{Leininger2004}. Kim~\cite[Theorem~4.2]{Kim2025MappingClasses} also realizes an $E_{10}$ twist product on the complement of an invariant cubic in a real
rational surface.

\subsection{The homological action}
\label{subsec:lehmer-homological-calculation}
Let $c_i$ be the core circles of the annuli in $F$, as in Section~\ref{subsec:lehmer-fitted}. Orient the curves so that intersections from even to odd indices are positive. In the orders $(c_0,c_2,c_4,c_6,c_8)$ and $(c_1,c_3,c_5,c_7,c_9)$ their intersection matrix is
\[
 N=\begin{pmatrix}
 0&1&0&0&0\\1&1&0&0&0\\0&1&1&0&0\\0&0&1&1&0\\0&0&0&1&1
 \end{pmatrix}.
\]
The curves $c_i$ form a basis of $H_1(F;\Z)$. Multiplying the two
multitwist matrices gives
\begin{equation}\label{eq:lehmer-surface-homology}
 (h_0)_*|_{H_1}=
 \begin{pmatrix}I&N\\0&I\end{pmatrix}
 \begin{pmatrix}I&0\\-N^{\transpose}&I\end{pmatrix}
 =\begin{pmatrix}I-NN^{\transpose}&N\\-N^{\transpose}&I\end{pmatrix}.
\end{equation}
Consequently
\[
 \det(tI-(h_0)_*|_{H_1})
 =\det\bigl((t-1)^2I_5+tNN^{\transpose}\bigr)=L(-t),
\]
where
\[
 L(t)=t^{10}+t^9-t^7-t^6-t^5-t^4-t^3+t+1.
\]
Therefore $(h_0)_*$ has spectral radius $\lambda_{\mathrm Le}$. This is the negative Coxeter action of \cite[Theorem~8.2]{Leininger2004}.

\subsection{The spine graph and its transition matrix}
\label{subsec:train-track-background}

We use the graph representatives constructed by Bestvina--Handel to find a representative of $h_0$ with the desired intersection matrx.

A \emph{spine} of a punctured surface $S$ is a finite embedded graph $\Gamma\subset S$ onto which $S$ deformation retracts.
Given the spine $\Gamma$, we choose a compact regular neighborhood $N$ with a $0$-handle $D_v$ for each vertex and a $1$-handle for each edge $e$. Write $c_e$ and $k_e$ for the corresponding core and cocore of each $1$-handle.

Let $T\colon\Gamma\to\Gamma$ be a graph map sending vertices
to vertices and each oriented edge to a nonconstant edge path.
Choose orientations on the edges $e_1,\ldots,e_r$.
The \emph{transition matrix} of $T$ is
\begin{equation}\label{eq:train-track-transition}
 M_{ij}:=\#\{\text{occurrences of }e_i^{\pm1}
                       \text{ in }T(e_j)\}.
\end{equation}
Both directions are counted positively; the source edge indexes
the column, as for geometric intersection matrices.

We use the following consequence of the Bestvina--Handel
construction.

\begin{theorem}[{\cite[Section~3, pp.~114--122]
{BestvinaHandel1995}}]
\label{thm:surface-train-track}
Let $S$ be a connected oriented surface of finite type with exactly one puncture and no boundary, and let $[f]$ be an orientation-preserving pseudo-Anosov mapping class with stretch factor $\lambda(f)$.
Then there exist an embedded spine $\Gamma\subset S$, a graph map $T\colon\Gamma\to\Gamma$, and a compact regular neighborhood $N$ of $\Gamma$, satisfying the following properties.
\begin{enumerate}[label=\textup{(\arabic*)}]
\item The map $T$ represents $[f]$: the maps $T$ and
$f|_\Gamma$ are homotopic as maps from $\Gamma$ into $S$.

\item The transition matrix $M$ is irreducible and satisfies
\begin{equation}\label{eq:train-track-dilatation}
 \rho(M)=\lambda(f).
\end{equation}

\item There is an embedding $\Phi\colon N\hookrightarrow N$ that extends to a homeomorphism of $S$ in $[f]$ and transversely preserves the handle decomposition of $N$, with geometric intersection matrix $G_1(\Phi)=M$, i.e.
\[
 \#\bigl(\Phi(c_{e_j})\cap k_{e_i}\bigr)=M_{ij},
 \qquad 1\le i,j\le r.
\]
\end{enumerate}
\end{theorem}

\begin{remark}
The theorem follows from Bestvina--Handel's \cite[Theorem~3.1.3]{BestvinaHandel1995}, the algorithm in Section~3.2, and the equality $\rho(M)=\lambda(f)$ established in Sections~3.3--3.4. The language in \cite{BestvinaHandel1995} is slightly different from the handle decomposition language here. Their ``fibered surface'' is $N$ with its handle decomposition: the ``junctions'' are the $0$-handles, and the ``strips'' are the $1$-handles.

The algorithm produces a graph map $T\colon\Gamma\to\Gamma$ with irreducible transition matrix such that no iterate $T^k(e)$ of an edge backtracks. Bestvina and Handel call this representative \emph{efficient}. They use it to construct a train track and a pseudo-Anosov representative with stretch factor $\rho(M)$. Each occurrence of $e_i^{\pm1}$ in $T(e_j)$ corresponds to one intersection of $\Phi(c_{e_j})$ with $k_{e_i}$, so the geometric intersection matrix is $M$.

After an ambient isotopy of $S$, we can arrange
\[
 \Phi(N)\subset\operatorname{int}N,\qquad
 \Phi\left(\bigcup_vD_v\right)\subset\bigcup_v\operatorname{int}D_v.
\]
\end{remark}

\subsection{Proof of the surface lemma}
\label{subsec:lehmer-application}

We now apply Theorem~\ref{thm:surface-train-track} to the mapping class $[h_0]$ to prove Lemma~\ref{lem:lehmer-surface-entropy}.
\begin{proof}[Proof of Lemma~\ref{lem:lehmer-surface-entropy}]
We cap $\partial F$ and mark a point $p$ in the capping disk to obtain a marked genus-five surface $(\overline F,p)$. The even and odd multicurves fill $\overline F\setminus\{p\}$: a regular neighborhood of their union is isotopic to $F$, and its complement is a punctured disk. By \cite[Theorems~8.1 and~8.2]{Leininger2004}, the mapping class $[h_0]$ is pseudo-Anosov with dilatation equal to the homological spectral radius $\lambda_{\mathrm Le}$. 

Apply Theorem~\ref{thm:surface-train-track} to $[h_0]$ on $\overline F\setminus\{p\}$, and let $T\colon\Gamma\to\Gamma$, $N$, and $\Phi$ be as in the theorem.

Place $N$ in $\Int F_0$, with $F\setminus\Int N$ an annulus. Let $m$ and $r$ be the numbers of vertices and edges of $\Gamma$.
Since $\Gamma$ is a spine of $F$,
\[
 m-r=\chi(F)=-9,\qquad r=m+9.
\]
Denote the $0$-handles by $D_j$, with core points $v_j$ ($1\le j\le m$), and the $1$-handles by $B_i$, with cores $c_i$ and cocores $k_i$ ($1\le i\le r$).

We next choose a smooth approximation $\Psi\colon N\hookrightarrow N$ of $\Phi$ that preserves the handle filtration and satisfies $G_1(\Psi)=M$. The images $\Phi(B_i)$ are compact and pairwise disjoint, so we can smooth them within pairwise disjoint neighborhoods in $N$. We likewise keep each $\Psi(D_j)$ in a small neighborhood of $\Phi(D_j)$ contained in $\bigcup_\ell\Int D_\ell$. Near each of the finitely many core--cocore crossings, we choose the approximation to have a single transverse intersection; away from these neighborhoods, we introduce no new intersections.

Both $N$ and $\Psi(N)$ have annular complements in $F$, so we extend $\Psi$ to a smooth orientation-preserving diffeomorphism $h\colon F\to F$ that is the identity on $F\setminus\Int F_0$. We can then compose this extension with a suitable power of a Dehn twist supported in $F_0\setminus\Int N$ to arrange that $h$ is isotopic to $h_0$ relative to $\partial F$. This changes only the extension across the annulus, so $h$ still transversely preserves $\bigcup_j D_j\subset N$ and satisfies $G_1(h)=M$.

By the correspondence between handles and elementary Morse cobordisms \cite[Theorems~3.12--3.13 and the remark on simultaneous attachments on p.~35]{Milnor1965}, we may choose a Morse function $G_F$ and an adapted metric realizing this handle decomposition, with $X_F=-\nabla G_F$ Morse--Smale, with sinks $v_j$ and saddles $c_i\cap k_i$. In each $1$-handle $B_i$, the unstable and stable manifolds of the saddle $c_i\cap k_i$ intersect $B_i$ in its core $c_i$ and cocore $k_i$, respectively. Moreover, $X_F$ points strictly inwards on $\partial N$ and $\partial F$. It follows that $h$ transversely preserves the levels of $X_F$, with $G_1(h,X_F)=M$. Each point $h(v_j)$ belongs to the stable manifold of exactly one sink, so each column of $G_0(h,X_F)$ has one entry equal to $1$ and all other entries equal to $0$. We therefore obtain
\[
 \rho(G_0(h,X_F))=1,
 \qquad \rho(G_1(h,X_F))=\rho(M)=\lambda_{\mathrm Le}>1.
\]

Combined with Subsection~\ref{subsec:lehmer-homological-calculation}, this proves Lemma~\ref{lem:lehmer-surface-entropy}.
\end{proof}

\section{The isotopy class}
\label{subsec:mcmullen-isotopy}
\label{sec:mcmullen-isotopy}

In this section, we prove that our lifted page-flipping diffeomorphism $\widehat g$ is smoothly isotopic to McMullen's Lehmer automorphism under a suitable identification of their underlying smooth surfaces.

\begin{theorem}\label{thm:lehmer-mcmullen-isotopy}
There is an orientation-preserving identification of McMullen's blown-up surface with $X_{10}$ under which its Lehmer automorphism $F_{\mathrm{McM}}$ is smoothly isotopic to $\widehat g$.
\end{theorem}

Let $S_i$ be the spheres in $W$ as in Section~\ref{subsec:lehmer-fitted}. The proof first identifies McMullen's automorphism with product of sphere Dehn twists 
\[
 \mathcal T:=(\tau_{S_0}\tau_{S_2}\tau_{S_4}\tau_{S_6}\tau_{S_8})
             (\tau_{S_1}\tau_{S_3}\tau_{S_5}\tau_{S_7}\tau_{S_9})
\] up to smooth isotopy, and then identifies $\widehat g|_W$ with $\mathcal T$ up to an isotopy in $W$ that fixes the boundary $\partial W$.

\subsection{Isotopy to sphere Dehn twists}

For an embedded sphere $S$ of self-intersection $-2$, we define its \emph{sphere Dehn twist} $\tau_S$ to be a diffeomorphism supported in a tubular neighborhood of $S$.
We identify the tubular neighborhood with the cotangent disk bundle of $S^2$ given by coordinates $(q,p)\in\R^3\times\R^3$, with $|q|=1$ and $q\cdot p=0$ and choose a smooth function $\vartheta(r)$ equal to $\pi$ near $r=0$ and to $0$ near the boundary of the disk bundle. 

Take
\[
 \tau_S(q,p):= \left(\cos\vartheta({|p|})\,q+   \sin\vartheta({|p|})\frac p {|p|},\,     -{|p|}\sin\vartheta({|p|})\,q+\cos\vartheta({|p|})\,p\right);
             \qquad \tau_S(q,0)=(-q,0)
\]
extended by the identity outside the neighborhood. Then its smooth isotopy class is independent of these choices, and its action on homology is
\[
 (\tau_S)_*x=x+(x\cdot[S])[S].
\]

The following proposition will be proved in the remaining subsections.

\begin{proposition}\label{lem:lehmer-lift-twists}
The map $\widehat g|_W$ is smoothly isotopic to $\mathcal T=(\tau_{S_0}\tau_{S_2}\tau_{S_4}\tau_{S_6}\tau_{S_8})
             (\tau_{S_1}\tau_{S_3}\tau_{S_5}\tau_{S_7}\tau_{S_9})$ by an isotopy relative to $\partial W$.
\end{proposition}

With this identification, we only need to show that $\mathcal T$ is isotopic to McMullen's automorphism.

\begin{proof}[Proof of Theorem~\ref{thm:lehmer-mcmullen-isotopy}]
We first identify the homological actions of $\mathcal T$ and McMullen's automorphism. Write $Y$ for
McMullen's complex surface and $F_{\mathrm{McM}}\colon Y\to Y$ for
its automorphism. In the standard marking in~\cite[Sections~8 and~11]{McMullen2007Blowups}, $(F_{\mathrm{McM}})_*$
is the Coxeter element
\[
 c=(\tau_{S_1}\cdots\tau_{S_9}\tau_{S_0})_*.
\]

Since $\mathcal T_*$ is also a Coxeter element and the Coxeter
diagram is a tree, the two actions are conjugate in the Weyl group. Each simple reflection is
induced by the corresponding sphere twist. We may therefore choose
a word $u$ in these twists such that
\[
 u_*\,\mathcal T_*\,u_*^{-1}=c.
\]

By Shevchishin's theorem, two symplectomorphisms of a fixed
rational symplectic four-manifold $(X,\omega)$ that induce the same
action on $H_2(X;\Z)$ are smoothly isotopic
\cite[Corollary~2(i)]{Shevchishin2010}. Choose a K\"ahler form
$\omega$ on the reference blowup $X_{10}$, and let $\mathcal C$ be
its path component in the space of symplectic forms. Pullback by a
diffeomorphism permutes these components, so to prove that it
preserves $\mathcal C$ it suffices to show that it takes one form in
$\mathcal C$ to another.

Each $S_i$ is a holomorphic $(-2)$-sphere and hence is
$\omega$-symplectic. By Shevchishin's deformation lemma~\cite[Lemma~1.6(ii)]{Shevchishin2010}, there is
a path from $\omega$ to a symplectic form $\sigma_i$ for which $S_i$ is Lagrangian. Therefore a representative of $\tau_{S_i}$, namely the symplectic Dehn twist, fixes $\sigma_i$. Thus $\tau_{S_i}$ preserves $\mathcal C$. This applies to each sphere separately, so both $\mathcal T$ and $u$ preserve $\mathcal C$.

To identify $X_{10}$ with $Y$, join their ordered sequences of blowup centers by a path. Trivializing
the smooth family of surfaces along the chosen path gives a
diffeomorphism $b\colon X_{10}\to Y$.
The line class and the total transforms of the ordered exceptional
classes extend over the family, so $b$ respects the standard markings.
Let $h=b\circ u$ and $F=h^{-1}F_{\mathrm{McM}}h$. Then
\[
 F_*=u_*^{-1}c\,u_*=\mathcal T_*.
\]

The same family relates the K\"ahler forms on the two surfaces.
The universal family of ordered blowups has projective total space,
since at each stage it is obtained by blowing up a fiber product
along its relative diagonal. Restrict a K\"ahler form on
that total space to the fibers along our path, and write $\omega_Y$
for its restriction to the last fiber $Y$. Pulling these restrictions
back by the trivialization gives a path from a K\"ahler form on
$X_{10}$ to $b^*\omega_Y$. The starting form lies in $\mathcal C$
by convexity of the K\"ahler forms on the reference surface.
Consequently $b^*\omega_Y\in\mathcal C$, and
$h^*\omega_Y=u^*b^*\omega_Y\in\mathcal C$ as well.
Since $F_{\mathrm{McM}}$ is holomorphic on $Y$, the segment
\[
 (1-t)\omega_Y+tF_{\mathrm{McM}}^*\omega_Y,\qquad 0\le t\le1,
\]
consists of K\"ahler forms on $Y$. Its pullback by $h$ joins
$h^*\omega_Y$ to $F^*(h^*\omega_Y)$. Thus $F$ preserves $\mathcal C$.

Now let $d=F^{-1}\mathcal T$. Since both factors preserve
$\mathcal C$, the forms $\omega$ and $d^*\omega$ are deformation
equivalent. They are also cohomologous because $d_*=\mathrm{id}$ on
$H_2(X_{10};\Z)$. McDuff's theorem~\cite[Theorem~1.2]{McDuff1998Deformation} joins them through cohomologous
symplectic forms .
Moser's argument gives a diffeomorphism $a$ smoothly isotopic to
the identity such that $a^*d^*\omega=\omega$. Hence $d\circ a$ is
an $\omega$-symplectomorphism acting trivially on $H_2(X_{10};\Z)$.
Shevchishin's theorem applied to $d\circ a$ and the identity shows
that $d\circ a$, and hence $d$, is smoothly isotopic to the identity.
Thus $h\mathcal T h^{-1}$ is smoothly isotopic to $F_{\mathrm{McM}}$
on $Y$. Together with Proposition~\ref{lem:lehmer-lift-twists},
this proves the theorem.
\end{proof}

\subsection{The Lefschetz fibration with fiber \texorpdfstring{$W$}{W}}

Start with the product fibration $D^2\times D^2\to D^2$, whose fiber is a disk. Perform ten positive Lefschetz stabilizations corresponding to the Hopf bands of our page $F$.
At each step, attach a $1$-handle to the fiber and add a vanishing
cycle that passes once through this handle. The corresponding
$2$-handle of the total space has framing $-1$ relative to the
fiber. It cancels the new $1$-handle, while the boundary page
acquires the prescribed positive Hopf band
\cite[Sections~7 and~9]{ApostolakisPiergalliniZuddas2013}.
At each stabilization the new twist can be inserted at any
position in the monodromy sequence. Choose its position so that the final factorization is the one defining $h_0$.
Thus the total space remains $B^4$, and we obtain
\[
 p\colon B^4\longrightarrow D^2
\]
with regular fiber diffeomorphic to $F$; the induced open book on $\partial B^4=S^3$ is the one used in our construction.

Arrange that the ten critical values $a_0,\ldots,a_9$ of $p$ are distinct. Near the corresponding critical point, $p$ has local complex-coordinate expression $ p(z_1,z_2)=a_i+z_1^2+z_2^2.$

We now add one complex coordinate and consider the fibration
\[
 \Pi\colon B^4\times\mathbb C\longrightarrow\mathbb C,
 \qquad \Pi(x,w)=p(x)+w^2.
\]
It has one Lefschetz critical point over each $a_i$ and no others. To obtain compact fibers, choose
$\max_i|a_i|<\rho<R<1$, with $\rho$ close to $1$, and restrict to
\[
 \mathcal E:=\{(x,w)\in B^4\times\mathbb C:|p(x)+w^2|\le R\},
 \qquad D_R:=\{t\in\mathbb C:|t|\le R\}.
\]
The domain $\mathcal E$ is compact, since $|w|^2\le R+1$.
Away from the critical values $a_i$, the restricted map
$\Pi\colon\mathcal E\to D_R$ is a smooth bundle with compact
four-dimensional fibers
\[
 W_t=\{(x,w)\in B^4\times\mathbb C:w^2=t-p(x)\}.
\]
We round the boundary corners compatibly with this bundle.
Projection to the first coordinate gives a double branched cover
\[
 q_t\colon W_t\longrightarrow B^4,\qquad q_t(x,w)=x
\] branched along the surface $p^{-1}(t)\simeq F$. Let $q\colon W\to B^4$ denote the double cover $\pi$ constructed
in Subsection~\ref{subsec:lehmer-quotient}, with branch surface
$F$ and chosen radius function $r$ in $B^4$.

Take a loop $t_\theta:=\rho e^{2\pi i\theta}$ for $0\le\theta\le1$ in the base $D_R$, so $t_0=t_1=\rho$.

\begin{lemma}\label{lem:lehmer-fiber-monodromy}
Every regular fiber of $\Pi$ is diffeomorphic to $W$.
There are diffeomorphisms $j\colon B^4\to B^4$ and
$\widehat j\colon W\to W_{t_0}$, a smooth family
$U_\theta\in\Diff(B^4)$, and a trivialization
$\widehat U_\theta\colon W_{t_0}\to W_{t_\theta}$, with
$U_0=\id$ and $\widehat U_0=\id$, for which the following
diagram commutes (where the upward arrows are inclusions):
\[
\begin{tikzpicture}[baseline=(current bounding box.center),x=3.8cm,y=1.4cm]
 \node (W) at (0,2) {$W$};
 \node (Wzero) at (1,2) {$W_{t_0}$};
 \node (Wt) at (2,2) {$W_{t_\theta}$};
 \node (B) at (0,1) {$B^4$};
 \node (Bzero) at (1,1) {$B^4$};
 \node (Bt) at (2,1) {$B^4$};
 \node (F) at (0,0) {$F$};
 \node (Fzero) at (1,0) {$p^{-1}(t_0)$};
 \node (Ft) at (2,0) {$p^{-1}(t_\theta)$};
 \draw[->] (W) -- node[above] {$\widehat j$} (Wzero);
 \draw[->] (Wzero) -- node[above] {$\widehat U_\theta$} (Wt);
 \draw[->] (W) -- node[left] {$q$} (B);
 \draw[->] (Wzero) -- node[right] {$q_{t_0}$} (Bzero);
 \draw[->] (Wt) -- node[right] {$q_{t_\theta}$} (Bt);
 \draw[->] (B) -- node[above] {$j$} (Bzero);
 \draw[->] (Bzero) -- node[above] {$U_\theta$} (Bt);
 \draw[->] (F) -- (B);
 \draw[->] (Fzero) -- (Bzero);
 \draw[->] (Ft) -- (Bt);
 \draw[->] (F) -- node[below] {$j|_F$} (Fzero);
 \draw[->] (Fzero) -- node[below] {$U_\theta|_{p^{-1}(t_0)}$} (Ft);
\end{tikzpicture}.
\]
The monodromy
$\widehat U_1$ is smoothly
isotopic to $\widehat j\mathcal T\widehat j^{-1}$ (the isotopy need not be identity on
$\partial W_{t_0}$).
\end{lemma}

\begin{proof}
Choose $x_*\in\partial B^4$ with $|p(x_*)|=1$, away from the
corner of $p^{-1}(\partial D^2)$. This auxiliary point will
serve only to keep track of the choice of sheet in the double
covers. We make the following ambient isotopies fix a neighborhood
of $x_*$.

Radial transport over $\rho\le|t|\le1$ places $p^{-1}(t_0)$
just inside the boundary fiber $p^{-1}(1)$. Bending its boundary
collar to the binding, as in
\eqref{eq:lehmer-periodic-branch-collar} below, produces a pushed-in
copy of the entire boundary page. Adjusting its collar, depth,
and rounding gives an isotopy to $F$.
Let $j^{-1}\colon B^4\to B^4$ be the endpoint of its ambient
extension, so $j(F)=p^{-1}(t_0)$. Using compatible normal
coordinates, lift $j$ to $\widehat j\colon W\to W_{t_0}$, with
\[
 q_{t_0}\circ\widehat j=j\circ q.
\]
Transport along paths avoiding the $a_i$ then identifies every
regular fiber with $W_{t_0}$, and hence with $W$.

The surfaces $p^{-1}(t_\theta)$ form a smooth loop based at
$p^{-1}(t_0)$. Isotopy extension gives a family
$U_\theta\in\Diff(B^4)$ with $U_0=\id$ and
$U_\theta(p^{-1}(t_0))=p^{-1}(t_\theta)$.
Choose its normal maps to be oriented similarities in compatible
tubular coordinates. They lift smoothly through $z=w^2$;
away from the branch surfaces, use covering homotopy.
This gives the trivialization $\widehat U_\theta$, whose concrete
expression is
\[
 \begin{aligned}
 \widehat U_\theta(x,w)&=(U_\theta(x),w_\theta),\\
 w_\theta^2&=t_\theta-p(U_\theta(x)),\qquad w_0=w.
 \end{aligned}
\]
The square root is continued from its initial value, and the
normal-coordinate choice gives a smooth extension across the
branch surface. These maps satisfy the commutative diagram.

Over $x_*$, the equation is $w^2=t_\theta-p(x_*)$.
Since $\rho<|p(x_*)|=1$, its right-hand side has winding number
zero about $0$. A chosen square root therefore gives a periodic
sheet marking. Carry it to $W$ by $\widehat j^{-1}$ and keep this
marking in the comparisons below. It distinguishes the chosen
lift from its composition with the deck transformation.
The endpoint $\widehat U_1$ is the monodromy on $W_{t_0}$;
any two trivializations starting at the identity differ by a
path of diffeomorphisms of $W_{t_0}$ starting at the identity,
so their endpoints are isotopic.

For the ordered vanishing paths associated with the ten
stabilizations, the vanishing spheres of $\Pi$ are the doubles
of the vanishing disks of $p$ \cite[Section~6]{Seidel2010Suspension}.
The double cover of a $4$-ball branched along a pushed-in positive
Hopf band is the disk bundle of Euler number $-2$, with the doubled
disk as its zero section. At a plumbing square the covering
identifications interchange base and fiber coordinates.
Since $j^{-1}$ carries the same bands and plumbing squares to
those of $F$, $\widehat j^{-1}$ carries these spheres to
$S_0,\ldots,S_9$.
Picard--Lefschetz theory identifies monodromy around each critical
value with the corresponding sphere twist
(see \cite[Proposition~1.15]{Seidel2003ExactSequence} for the
symplectic version). The suspension uses the same critical
values and the same ordered vanishing paths as $p$, so the
factors occur in the order defining $h_0$. Hence
$\widehat j^{-1}\widehat U_1\widehat j$ is smoothly isotopic
to $\mathcal T$, allowing motion of $\partial W$.
\end{proof}

For the comparisons below, use $j$ and $\widehat j$ to identify
the original quotient ball and $W$ with the quotient ball of
$W_{t_0}$ and $W_{t_0}$, respectively. We continue to write
$U_\theta$ and $\widehat U_1$ for the transported maps
$j^{-1}U_\theta j$ and $\widehat j^{-1}\widehat U_1\widehat j$.
We retain the point $x_*$ and the sheet marking chosen in the proof.

\subsection{Matching the surface loop}

We next compare the loop of surfaces $U_\theta(F)$ with the loop
of surfaces obtained by turning the pages in our open book
construction. An isotopy between these loops of surfaces will
show that their lifted returns
$\widehat U_1$ and $\widehat g|_W$ are smoothly isotopic.

The maps in Lemma~\ref{lem:lehmer-fiber-monodromy} give a family of branch surfaces
\[
 U_\theta(F):=\{U_\theta(x):x\in F\}=j^{-1}(p^{-1}(t_\theta)),
 \qquad U_0(F)=U_1(F)=F.
\]
These images form a loop of surfaces, meaning a smooth $S^1$-family of embedded surfaces. 

Using the radial coordinates $(r,y)$ with center $o$, flipping page flow $\Psi_s$, and cutoff $\chi$ from the construction of $\widehat g$, define a $[0,1]$-family of diffeomorphisms $B_\theta\colon B^4\to B^4$ by
\[
 B_\theta(o)=o,\qquad
 B_\theta(r,y)=(r,\Psi_{\theta\chi(r)}(y)),\qquad 0\le\theta\le1.
\]

The flow $\Psi_s$ fixes the binding $K$; since $\chi=0$ near $r=1$, each $B_\theta$ is the identity near $\partial B^4$. The images $B_\theta(F)$ form a smooth loop of embedded surfaces, with $B_0(F)=B_1(F)=F$. We have $B_1=\bar g$, so the lift of $B_1$ that is the identity near $\partial W$ is $\widehat g|_W$.

The following lemma shows that to establish isotopy between the monodromy $\hat U$ and $\hat g$, it suffices to get an isotopy between the surface loops $U_\theta(F)$ and $B_\theta(F)$.

\begin{lemma}\label{lem:lehmer-loop-returns}
Suppose there is a smooth map
\[
 Q\colon[0,1]\times[0,1]\times F\longrightarrow B^4\setminus\{x_*\}
\]
such that each $Q_{s,\theta}:=Q(s,\theta,\cdot)$ is a proper
embedding and
\[
 \begin{gathered}
 Q_{0,\theta}(F)=U_\theta(F),\qquad
 Q_{1,\theta}(F)=B_\theta(F),\\
 Q_{s,0}(F)=Q_{s,1}(F)=F.
 \end{gathered}
\]
Then $\widehat U_1$ and $\widehat g|_W$ are smoothly isotopic on $W$.
\end{lemma}

\begin{proof}
Take the double covers $q_{s,\theta}\colon V_{s,\theta}\to B^4$
branched over $Q_{s,\theta}(F)$. The marked point over $x_*$ removes
the deck-transformation ambiguity and identifies
$V_{s,0}=V_{s,1}=W$.
Parametric isotopy extension for this family of images,
relative to $s=0,1$ and $\theta=0$, gives ambient paths carrying
$F$ to $Q_{s,\theta}(F)$, starting at the identity, fixing $x_*$,
and agreeing with $U_\theta$ and $B_\theta$ at $s=0,1$.
Here we may reparametrize the embeddings $Q_{s,\theta}$ without
changing any of their images.

To lift smoothly, straighten their normal maps in tubular
coordinates to oriented similarities, parametrically and relative
to the chosen transports at $s=0,1$. Polar decomposition gives
the required deformation of the normal linear maps, and tubular
coordinates extend it to neighborhoods. In the branch model
$z=w^2$, a similarity $z\mapsto az$ lifts as
$w\mapsto\sqrt a\,w$, with the sign fixed by continuation and
the marking. Away from the branch surfaces, use covering homotopy.
The resulting transports $\mathcal V_{s,\theta}\colon W\to V_{s,\theta}$,
with $\mathcal V_{s,0}=\id$, give the isotopy
$H_s:=\mathcal V_{s,1}\colon W\to W$.
\end{proof}

We next show that our family of surfaces $U_\theta(F)$ and
$B_\theta(F)$ are isotopic in this sense.
\begin{lemma}\label{lem:lehmer-branch-loops}
The loops $U_\theta(F)$ and
$B_\theta(F)$ satisfy the hypothesis of
Lemma~\ref{lem:lehmer-loop-returns}.
\end{lemma}

\begin{proof}
Before rounding corners, the boundary faces of $p$ are the
\emph{vertical face} $p^{-1}(\partial D^2)$ and the
\emph{horizontal face} $K\times D^2$, where $K=\partial F$.
The latter is the union of the fiber boundaries, with binding
$K\times\{0\}$. The boundary page at angle $\theta$ consists
of $p^{-1}(e^{2\pi i\theta})$ and the annulus
\[
 K\times\{a e^{2\pi i\theta}:0\le a\le1\}.
\]
We bend the moving boundary of $p^{-1}(t_\theta)$ to the binding
by attaching an inward-displaced version of this annulus.
Near the horizontal face, use coordinates
\[
 (k,u,z)\in K\times[0,\delta]\times D^2,\qquad p(k,u,z)=z,
\]
with $u=0$ on $\partial B^4$. Choose a smooth nondecreasing
$\eta\colon[0,\delta]\to[0,1]$, equal to $0$ near $0$ and
$1$ near $\delta$, and replace the fiber collar by
\begin{equation}\label{eq:lehmer-periodic-branch-collar}
 \{(k,u,\eta(u)t_\theta):k\in K,\ 0\le u\le\delta\}.
\end{equation}
This agrees with the fiber near $u=\delta$ and with the fixed
annulus $z=0$ near $u=0$.
For $0\le v\le1$, moving $t_\theta$ to
$(1-v+v\eta(u))t_\theta$ realizes the modification by disk
isotopies supported away from $\partial D^2$ and equal to
translations near the moving points. Conjugating the isotopy
at angle $0$ by rotation through $2\pi\theta$ makes it periodic.

Radial transport over $\rho\le|t|\le1$, tangent to the horizontal
face, places the rest of the fibers in a collar of the vertical
face. For $\rho$ close to $1$ and $\delta$ small, the modified
surfaces thus lie in a common collar of the rounded boundary.
At the corner their profile, for fixed $k,\theta$, is
\[
 (u,a)=(u,\rho\eta(u)),\qquad z=a e^{2\pi i\theta}.
\]
Deform this through embedded monotone curves to the profile of
our pushed-in page. By uniqueness of collars relative to the
outer boundary, change to the radial collar used for $B_\theta$,
with the same depth and rounding at every angle.
The resulting surfaces are $B_\theta(F)$: $B_\theta$ applies
$\Psi_\theta$ on the flat page and rounded corner and fixes
the radial binding annulus.

These operations fix $x_*$ and give a smooth family of embedded
surfaces $S_{s,\theta}\subset B^4$, periodic in $\theta$, with
\[
 S_{0,\theta}=p^{-1}(t_\theta),\qquad
 S_{1,\theta}=B_\theta(F),\qquad S_{s,0}=S_{s,1}.
\]
At $\theta=0$ use the isotopy defining $j^{-1}$ in
Lemma~\ref{lem:lehmer-fiber-monodromy}. Its ambient extension
$D_s$, fixing $x_*$, satisfies
\[
 D_0=\id,\qquad D_s(p^{-1}(t_0))=S_{s,0},\qquad D_1=j^{-1}.
\]
The surfaces $j^{-1}D_s^{-1}(S_{s,\theta})$ form a family of
loops based at $F$, equal to $U_\theta(F)$ at $s=0$ and
$B_\theta(F)$ at $s=1$.
Since the parameter square is contractible, this family admits
smooth parametrizations $Q_{s,\theta}\colon F\to B^4$ with
\[
 Q_{s,\theta}(F)=j^{-1}D_s^{-1}(S_{s,\theta}).
\]
Their images satisfy all the conditions of
Lemma~\ref{lem:lehmer-loop-returns}.
\end{proof}

\subsection{Fixing the boundary}

Combining Lemmas~\ref{lem:lehmer-fiber-monodromy}--\ref{lem:lehmer-branch-loops}
gives
\[
 \widehat g|_W\simeq\widehat U_1\simeq\mathcal T
       \quad\text{in }\Diff(W).
\]
This isotopy need not fix the boundary. To prove
Proposition~\ref{lem:lehmer-lift-twists}, we use the following
fact about our plumbing $W$.

\begin{lemma}\label{lem:lehmer-relative-boundary}
Let $f_0,f_1\in\Diff(W)$ be the identity near $\partial W$.
If they are smoothly isotopic, then they are smoothly isotopic by an isotopy which is identity near $\partial W$.
\end{lemma}

\begin{proof}
Let $\Diff(W;\partial W)$ denote the
diffeomorphisms fixing $\partial W$ pointwise. The restriction fibration gives
the exact sequence
\[
 \pi_1\Diff(W)\longrightarrow\pi_1\Diff(\partial W)
 \longrightarrow\pi_0\Diff(W;\partial W)\longrightarrow\pi_0\Diff(W)
\]
(see \cite[Section~6]{KonnoMallickTaniguchi2026}). It suffices to show
that the first map is surjective.

Rotate the normal disks to $S_3$ with weights $(0,1)$.
The $(-2)$-bundle transition changes weights $(a,b)$ to
$(-a,b+2a)$, and plumbing interchanges the two weights.
Consequently this action extends along each arm, with weights
\[
 (k,1-k)\quad\text{at the pole toward }S_3,\qquad
 (-k,k+1)\quad\text{at the opposite pole}
\]
on its $k$th sphere. Invariant disk neighborhoods and corner
rounding give a circle action on $W$ with period $2\pi$.
On $\partial W$ it is the Seifert fiber rotation: the arm lengths $1,2,6$
give multiplicities $2,3,7$, and a regular fiber over $S_3$
makes one full turn.

McCullough--Soma's theorem identifies this rotation loop as a
generator of $\pi_1\Diff_0(\partial W)\cong\Z$
\cite[Lemma~8.1 and proof of Theorem~9.1]{McCulloughSoma2013}.
Since it extends to a loop on $W$, the restriction map on
$\pi_1$ is surjective. Exactness therefore makes
$\pi_0\Diff(W;\partial W)\to\pi_0\Diff(W)$ injective.
Thus $f_0$ and $f_1$ are isotopic fixing $\partial W$ pointwise;
parametric collar straightening, relative to the endpoints,
makes the isotopy fixed on a neighborhood of $\partial W$.
\end{proof}

\begin{proof}[Proof of Proposition~\ref{lem:lehmer-lift-twists}]
The preceding comparison gives an isotopy from $\widehat g|_W$
to $\mathcal T$. Both maps are the identity near $\partial W$,
so Lemma~\ref{lem:lehmer-relative-boundary} makes this isotopy
fixed there. It extends by the identity over $X_{10}\setminus W$.
\end{proof}

\end{document}